\documentclass[12pt]{article}

\usepackage[margin=1in]{geometry}
\usepackage{amsmath,amssymb,amsfonts,amsthm,mathtools}
\usepackage{enumitem}
\usepackage{graphicx}
\usepackage{multirow}
\usepackage{mathrsfs}
\usepackage[title]{appendix}
\usepackage{xcolor}
\usepackage{textcomp}
\usepackage{manyfoot}
\usepackage{booktabs}
\usepackage{listings}
\usepackage{marvosym}
\usepackage[numbers,sort&compress]{natbib}
\usepackage[hidelinks]{hyperref}

\DeclareUnicodeCharacter{2011}{\mbox{-}}

\theoremstyle{plain}
\newtheorem{theorem}{Theorem}
\newtheorem{proposition}[theorem]{Proposition}
\newtheorem{lemma}[theorem]{Lemma}
\newtheorem{corollary}[theorem]{Corollary}
\theoremstyle{remark}

\newtheorem{remark}{Remark}
\theoremstyle{definition}

\newtheorem{assumption}{Assumption}

\newcommand{\R}{{\mathbb R}}
\newcommand{\spec}{\operatorname{spec}}

\newcommand{\C}{\mathbb{C}}
\newcommand{\norm}[1]{\left\lVert #1\right\rVert}
\newcommand{\ip}[2]{\left\langle #1,#2\right\rangle}
\newcommand{\Rea}{\operatorname{Re}}

\newcommand{\blfootnote}[1]{%
  \begingroup
  \renewcommand\thefootnote{}\footnote{#1}%
  \addtocounter{footnote}{-1}%
  \endgroup
}

\title{Uniform High-Frequency Spectral Bounds for Singularly Perturbed Block Operators}
\author{Anna Ghazaryan\textsuperscript{1}\qquad
        Yuri Latushkin\textsuperscript{2}\\[0.75em]
        \small \textsuperscript{1}\,Miami University, Oxford, OH, USA\\
        \small \textsuperscript{2}\,University of Missouri, Columbia, MO, USA}
\date{}

\begin{document}
\maketitle

\begin{abstract}
We prove a uniform bound on the unstable spectrum of a class of singularly perturbed block reaction–diffusion operators. Under a uniform negativity assumption on the fast reaction coefficient, the inverse estimate for the fast diagonal block cancels the singular factor in the coupling. A Schur-complement argument then gives a spectral bound independent of both the reaction-scale and diffusion parameters, including zero diffusion. We then extend the result to vector-valued components. % and apply it to the Rosenzweig--MacArthur, Holling--Tanner, mussel--algae, and FitzHugh--Nagumo systems.
The application of the result is illustrated on some  known models such as diffusive Rosenzweig--MacArthur model, Holling--Tanner model, and FitzHugh--Nagumo system. 
\end{abstract}

\textbf{Keywords}:  stability of waves, linearization operator, eigenvalue problem, population dynamics,  traveling  wave,   bounds on spectrum

\textbf{AMS MSC2020 Classification:}
35P15, %	Estimates of eigenvalues in context of PDEs\\
35P05, %	General topics in linear spectral theory for PDEs 
47A10, %	Spectrum, resolvent\\
47A75, %	Eigenvalue problems for linear operators\\
47A08, %	Operator matrices\\
92D25, %  Population Dynamics\\
35B25, % Singular perturbations,\\  
35K57. %  Reaction-diffusion equations

\blfootnote{%
  \Letter  \hspace{4pt} Anna Ghazaryan, email:  ghazarar@miamioh.edu\\[4pt]
 \phantom{a} \hspace{0.4cm}    Yuri Latushkin, email:  latushkiny@missouri.edu}

\section{Introduction}

The stability analysis of traveling fronts and pulses
requires information about the spectrum of the linearized
operator. In singularly perturbed systems, bounds obtained
by standard energy estimates may grow without bound as
the small parameters tend to zero. A parameter-independent
bound on the unstable spectrum allows one to choose a
common contour enclosing the unstable eigenvalues, as
needed in Evans-function calculations and the stability-index
bundle construction of Alexander, Gardner, and
Jones~\cite{AGJ}.

We consider the eigenvalue problem
\begin{align}
 \lambda U
 &=\epsilon U_{xx}+c_1U_x
   +\delta^{-1} a_{\epsilon,\delta}(x)U
   +\delta^{-1} b_{\epsilon,\delta}(x)W,
 \label{eq:U}\\
 \lambda W
 &=W_{xx}+c_2W_x
   +p_{\epsilon,\delta}(x)U+q_{\epsilon,\delta}(x)W,
 \label{eq:W}
\end{align}
on \(L^2(\mathbb R)\times L^2(\mathbb R)\).
The constants \(c_1,c_2\) are real, and the coefficient
functions are real-valued, measurable, and bounded.
A complex number \(\lambda\) is an eigenvalue if
\eqref{eq:U}--\eqref{eq:W} has a nonzero solution
\((U,W)\) in the operator domain specified below.
We first treat scalar \(U,W\), and then extend the
result to vector-valued components.
The parameters satisfy
$
 0\leq\epsilon\leq\epsilon_0$,  $
 0<\delta\leq\delta_0$,
with no restriction on their relative sizes.

We show that uniform negativity of the fast reaction
coefficient, together with uniform bounds on the
coefficients, gives a bound on the unstable spectrum
independent of \(\epsilon\) and \(\delta\).
The proof uses a Schur complement: the fast diagonal
inverse contributes a factor \(\delta\), which cancels
the factor \(\delta^{-1}\) in the coupling.
The argument also applies when \(\epsilon=0\).

One source of such eigenvalue problems is the linearization about a traveling front 
of a reaction--diffusion system
\begin{align}
 u_t&=\epsilon u_{zz}+\delta^{-1} f(u,w),
 \label{main-syst1}\\
 w_t&=w_{zz}+g(u,w),
 \label{main-syst2}
\end{align}
where \(z\in\mathbb R\), \(t\geq0\),
\(u=u(t,z)\), \(w=w(t,z)\), and \(f,g\) are smooth
on a neighborhood of the profiles under consideration. This type of system sometimes appears in population modeling. 
Our specific motivating example is the diffusive
Rosenzweig--MacArthur model
\begin{align}
 u_t&=\epsilon u_{zz}
      +\delta^{-1}\left(u(1-u)-\frac{uw}{1+u}\right),
 \label{RM1}\\
 w_t&=w_{zz}+\frac{w(u-\alpha)}{\eta+u},
 \label{RM2}
\end{align}
with \(0<\alpha<1\) and \(\eta>0\).
Here \(u\) and \(w\) denote the prey and predator biomass 
densities, respectively. Traveling fronts were
constructed in~\cite{CGM}, and their stability was
studied in~\cite{GLLM}, in the regime
\(0\leq\epsilon\ll\delta\ll1\).
Linearization about a front in the coordinate
\(x=z-ct\) gives \eqref{eq:U}--\eqref{eq:W},
with \(c_1=c_2=c\). The present argument recovers
the uniform spectral bound for these fronts under
hypotheses that also apply to other systems.

One of the main technical novelties of this paper is the systematic use of a Schur complement, a tool we believe is under appreciated  by the community, cf \cite{Tre, Ger,Zhang}.

In Section~\ref{S:scalar}, we prove the uniform spectral
bound for two scalar components.
Section~\ref{S:ext} treats vector-valued components.
In Section~\ref{S:BioMod}, we give a general front
existence result and verify the spectral hypotheses
for the Rosenzweig--MacArthur and Holling--Tanner models.
Section~\ref{sec:mussel-algae} considers a mussel--algae
model with zero diffusion in one component and different
transport coefficients. Finally, in
Section~\ref{sec:rho-formulation}, we formulate the
bound for an arbitrary positive reaction scale and apply
it to the FitzHugh--Nagumo system studied in~\cite{AGJ}.

\section{The scalar $U$ and $W$ case} \label{S:scalar}

We impose the following structural assumptions on the quantities in \eqref{eq:U}-\eqref{eq:W}.

\begin{assumption}[Uniform bounds on the coefficients]\label{a:coefficients}
There are constants $A$, $B$, $P$, $Q>0$, independent of $\epsilon$ and $\delta$, such that
\begin{equation}
 \norm{a_{\epsilon,\delta}}_{L^\infty}\leq A \qquad  \norm{b_{\epsilon,\delta}}_{L^\infty}\leq B,
 \qquad
 \norm{p_{\epsilon,\delta}}_{L^\infty}\leq P,
 \qquad
 \norm{q_{\epsilon,\delta}}_{L^\infty}\leq Q.
 \label{eq:coefficient-bounds}
\end{equation}
\end{assumption}

In what follows we refer to  $u$ as a fast variable and to  the equation \eqref{eq:U} and operators associated with it as fast. The equation \eqref{eq:W}  and operators associated with it  we call slow. This terminology is inherited from the Geometric Singular Perturbation theory, cf. \cite{Fenichel1979, Jones1995, Kuehn}.

\begin{assumption}[Uniform damping for the  fast operator]\label{a:damping}
There exists $\nu>0$, independent of $\epsilon$ and $\delta$, such that
\begin{equation}
 a_{\epsilon,\delta}(x)\leq-\nu
 \qquad\text{for } x\in\R.
 \label{eq:damping}
\end{equation}
\end{assumption}
For $\lambda\in\C$, define
\begin{align}
 A_{11}^{\epsilon,\delta}(\lambda)
 &=\epsilon\partial_x^2+c_1\partial_x
   +\delta^{-1}a_{\epsilon,\delta}(x)-\lambda,
 \label{eq:A11}\\
 A_{22}^{\epsilon,\delta}(\lambda)
 &=\partial_x^2+c_2\partial_x
   +q_{\epsilon,\delta}(x)-\lambda,
 \label{eq:A22}\\
 A_{12}^{\epsilon,\delta}
 &=\delta^{-1}b_{\epsilon,\delta}(x),
 \qquad
 A_{21}^{\epsilon,\delta}=p_{\epsilon,\delta}(x).
 \label{eq:offdiag}
\end{align}
For $\epsilon>0$, the natural domain of $A_{11}^{\epsilon,\delta}$ is $H^2(\R)$; for $\epsilon=0$ and $c_1\neq0$, it is $H^1(\R)$. If $\epsilon=c_1=0$, $A_{11}^{\epsilon,\delta}$ is a multiplication operator on $L^2(\R)$.

The second diagonal  operator $A_{22}^{\epsilon,\delta}$   satisfies  the following  uniform high-frequency resolvent estimate. 
Here by  a high-frequency estimate we simply mean an estimate that holds for the spectral parameter \(|\lambda|\) with sufficiently large modulus.

\begin{corollary}[Uniform estimate for the  resolvent of the slow operator] \label{a:resolvent}
There exist constants $C_{22}>0$ and $R_{22}>0$, independent of $\epsilon$ and $\delta$, such that, whenever
\begin{equation}
 \Rea\lambda\geq0,
 \qquad |\lambda|\geq R_{22},
 \label{eq:lambda-region}
\end{equation}
the operator $A_{22}^{\epsilon,\delta}(\lambda)$ is invertible on $L^2(\R)$ and
\begin{equation}
 \norm{\bigl(A_{22}^{\epsilon,\delta}(\lambda)\bigr)^{-1}}_{L^2\to L^2}
 \leq C_{22}/ |\lambda|.
 \label{eq:A22-resolvent}
\end{equation}
\end{corollary}

For the uniformly elliptic operator in \eqref{eq:A22}, Corollary~\ref{a:resolvent} follows from standard sectorial resolvent estimates \cite{Pazy}  since   $q_{\epsilon,\delta}$ is uniformly bounded  by    Assumption~\ref{a:coefficients}.

%\subsection{The fast-block estimate}
On the other hand, Assumption~\ref{a:damping} implies the following uniform bounds on $\norm{\bigl(A_{11}^{\epsilon,\delta}(\lambda)\bigr)^{-1}}_{L^2\to L^2}$.
\begin{lemma}[Uniform inverse bound for the fast operator]\label{lem:A11}
Suppose Assumption~\ref{a:damping} holds. For every $\lambda$ with $\Rea\lambda\geq0$, the operator $A_{11}^{\epsilon,\delta}(\lambda)$ is invertible and
\begin{equation}
 \norm{\bigl(A_{11}^{\epsilon,\delta}(\lambda)\bigr)^{-1}}_{L^2\to L^2}
 \leq \frac{\delta}{\nu},
 \label{eq:A11-inverse}
\end{equation}
uniformly for $0<\delta\leq\delta_0$ and $0\leq\epsilon\leq\epsilon_0$.
\end{lemma}

\begin{proof}
%We consider the cases of $\epsilon>0$ and $\epsilon=0$ separately. 
%First we suppose $\epsilon0$. 
For $u\in H^2(\R)$, integration by parts gives
\begin{align*}
 -\Rea\ip{A_{11}^{\epsilon,\delta}(\lambda)u}{u}
 &=\epsilon\norm{u_x}_2^2
   -\delta^{-1}\int_{\R}a_{\epsilon,\delta}(x)|u(x)|^2\,dx
   +\Rea\lambda\norm{u}_2^2\\
 &\geq
 \left(\frac{\nu}{\delta}+\Rea\lambda\right)\norm{u}_2^2 \geq
 \frac{\nu}{\delta}\norm{u}_2^2.
\end{align*}
since  the convection term  $\int_{\R} c_1u_x(x) \bar{u}(x)\,dx$  has zero real part. Using Cauchy-Schwarz inequality 
\begin{equation}
 -\Rea\ip{A_{11}^{\epsilon,\delta}(\lambda)u}{u} \leq \left  |\ip{A_{11}^{\epsilon,\delta}(\lambda)u}{u} \right | \leq \norm {A_{11}^{\epsilon,\delta}(\lambda) u}_2 \norm{u}_2 
\end{equation}

Consequently,
%\begin{equation} \norm {A_{11}^{\epsilon,\delta}(\lambda)}_2 \|u\|_2  \geq \frac{\nu}{\delta}\|u\|_2^2, \end{equation}.  which implies
\begin{equation}
 \|u\|_2\leq\frac{\delta}{\nu}
 \norm{A_{11}^{\epsilon,\delta}(\lambda)u}_2.
 \label{eq:coercive}
\end{equation}

The operators $A_{11}^{\epsilon,\delta}(\lambda)$ are closed on their respective domains: $H^2(\mathbb R)$ for $\epsilon>0$, $H^1(\mathbb R)$ for $\epsilon=0$ and $c_1\ne 0$, and $L^2(\mathbb R)$ for $\epsilon=c_1=0$. The preceding estimate holds on each of these domains and also holds for the corresponding adjoint operators, since the convection term changes sign but still contributes nothing to the real part of the inner product. Consequently, $A_{11}^{\epsilon,\delta}(\lambda)$ is injective and has closed range, while the same estimate for its adjoint implies that the range is dense in $L^2(\mathbb R)$. It follows that $A_{11}^{\epsilon,\delta}(\lambda)$ is surjective and hence invertible, with  the estimate \eqref{eq:A11-inverse}. 
%\[ \left\| \left(A_{11}^{\epsilon,\delta}(\lambda)\right)^{-1} \right\|_{L^2\to L^2} \le \frac{\delta}{\nu}.\]
The estimate holds uniformly for all
$0\le\epsilon\le\epsilon_0$, including $\epsilon=0$.
\end{proof}

The important feature of \eqref{eq:A11-inverse} is the factor $\delta$. It exactly cancels the factor $\delta^{-1}$ in the coupling operator $A_{12}^{\epsilon,\delta}$. We are now ready to prove our main result about existence of  uniform bounds on the spectrum for the case of scalar $U$ and $W$.

%\subsection{A uniform high-frequency spectral bound}

\begin{theorem}[Uniform enclosure of the spectrum]\label{thm:main}
Suppose Assumptions~\ref{a:coefficients} and~\ref{a:damping} hold. Set
\begin{equation}
 R_*=\max\left\{R_{22},C_{22}BP/\nu\right\}.
 \label{eq:Rstar}
\end{equation}
If
\begin{equation}
 \Rea\lambda\geq0,
 \qquad |\lambda|>R_*,
 \label{eq:outside}
\end{equation}
then the block operator associated with \eqref{eq:U}--\eqref{eq:W} is invertible. In particular, the eigenvalue problem has no nontrivial $L^2(\R)\times L^2(\R)$ solution in the region \eqref{eq:outside}.

The resulting high-frequency spectral bound is uniform for
$
 0<\delta\leq\delta_0$,
$0\leq\epsilon\leq\epsilon_0$.
\end{theorem}

\begin{proof}
Write the eigenvalue problem as
\begin{equation}
 \mathcal A^{\epsilon,\delta}(\lambda)
 \begin{pmatrix}U\\W\end{pmatrix}=0,
 \qquad
 \mathcal A^{\epsilon,\delta}(\lambda)=
 \begin{pmatrix}
 A_{11}^{\epsilon,\delta}(\lambda)&A_{12}^{\epsilon,\delta}\\
 A_{21}^{\epsilon,\delta}&A_{22}^{\epsilon,\delta}(\lambda)
 \end{pmatrix}.
 \label{eq:block}
\end{equation}
For $\lambda$ satisfying \eqref{eq:outside}, both diagonal blocks are invertible. We first derive the relevant Schur complement and record the operator ordering. Consider the inhomogeneous system
\begin{align}
 A_{11}^{\epsilon,\delta}(\lambda)U
 +A_{12}^{\epsilon,\delta}W&=F_1,
 \label{eq:inhomogeneous-first}\\
 A_{21}^{\epsilon,\delta}U
 +A_{22}^{\epsilon,\delta}(\lambda)W&=F_2.
 \label{eq:inhomogeneous-second}
\end{align}
Since $A_{22}^{\epsilon,\delta}(\lambda)$ is invertible, \eqref{eq:inhomogeneous-second} gives
\begin{equation}
 W=\bigl(A_{22}^{\epsilon,\delta}(\lambda)\bigr)^{-1}
 \left(F_2-A_{21}^{\epsilon,\delta}U\right).
 \label{eq:eliminate-W}
\end{equation}
Substitution into \eqref{eq:inhomogeneous-first} yields
\begin{equation}
 S^{\epsilon,\delta}(\lambda)U
 =F_1-A_{12}^{\epsilon,\delta}
 \bigl(A_{22}^{\epsilon,\delta}(\lambda)\bigr)^{-1}F_2,
 \label{eq:reduced-U}
\end{equation}
where the Schur complement of $A_{22}^{\epsilon,\delta}(\lambda)$ is
\begin{equation}
 S^{\epsilon,\delta}(\lambda)
 =A_{11}^{\epsilon,\delta}(\lambda)  -A_{12}^{\epsilon,\delta} \bigl(A_{22}^{\epsilon,\delta}(\lambda)\bigr)^{-1} A_{21}^{\epsilon,\delta}  =A_{11}^{\epsilon,\delta}(\lambda)   \left[I-K^{\epsilon,\delta}(\lambda)\right],
 \label{eq:schur}
\end{equation}
where
\begin{equation}
 K^{\epsilon,\delta}(\lambda)
 =\bigl(A_{11}^{\epsilon,\delta}(\lambda)\bigr)^{-1}
  A_{12}^{\epsilon,\delta}
  \bigl(A_{22}^{\epsilon,\delta}(\lambda)\bigr)^{-1}
  A_{21}^{\epsilon,\delta}.
 \label{eq:K}
\end{equation}
The order of the factors in \eqref{eq:K} is essential, since these operators need not commute. 
%The factorization in \eqref{eq:schur} is valid because
%\begin{align*} A_{11}^{\epsilon,\delta}(\lambda)  \left[I-K^{\epsilon,\delta}(\lambda)\right]  & =A_{11}^{\epsilon,\delta}(\lambda)\\  &\quad-A_{12}^{\epsilon,\delta}  \bigl(A_{22}^{\epsilon,\delta}(\lambda)\bigr)^{-1}  A_{21}^{\epsilon,\delta}.\end{align*}

The full block operator has the standard factorization
\begin{equation}
 \mathcal A^{\epsilon,\delta}(\lambda)
 =
 \begin{pmatrix}
 I&A_{12}^{\epsilon,\delta}
 \bigl(A_{22}^{\epsilon,\delta}(\lambda)\bigr)^{-1}\\
 0&I
 \end{pmatrix}
 \begin{pmatrix}
 S^{\epsilon,\delta}(\lambda)&0\\
 A_{21}^{\epsilon,\delta}&A_{22}^{\epsilon,\delta}(\lambda)
 \end{pmatrix}.
 \label{eq:block-factorization}
\end{equation}
Consequently, once $A_{22}^{\epsilon,\delta}(\lambda)$ is invertible, the full block operator is invertible if and only if the Schur complement is invertible.

By Lemma~\ref{lem:A11}, Assumption~\ref{a:coefficients}, and Corollary~\ref{a:resolvent},
\begin{equation}
 \norm{K^{\epsilon,\delta}(\lambda)}
 \leq
 \frac{\delta}{\nu}\cdot
 \frac{B}{\delta}\cdot
 \frac{C_{22}}{|\lambda|}\cdot P
 =\frac{C_{22}BP}{\nu|\lambda|}<1.
 \label{eq:K-bound}
\end{equation}
Therefore, $I-K^{\epsilon,\delta}(\lambda)$ is invertible by a Neumann series, and hence so is the Schur complement. The standard block factorization then implies that $\mathcal A^{\epsilon,\delta}(\lambda)$ is invertible.
\end{proof}

\begin{remark}[Domains in the Schur-complement argument]\label{rem:domains}
The Schur complement $S^{\epsilon,\delta}(\lambda)$ is an unbounded operator with domain
\(
 D\bigl(S^{\epsilon,\delta}(\lambda)\bigr)
 =D\bigl(A_{11}^{\epsilon,\delta}(\lambda)\bigr),
\)
whereas $K^{\epsilon,\delta}(\lambda)$ is bounded on $L^2(\R)$. The inverse of $A_{11}^{\epsilon,\delta}(\lambda)$ maps $L^2(\R)$ into its operator domain, while $A_{12}^{\epsilon,\delta}$, $A_{21}^{\epsilon,\delta}$, and the resolvent of $A_{22}^{\epsilon,\delta}(\lambda)$ act boundedly on $L^2(\R)$.  
Since \(K^{\epsilon,\delta}\) maps \(L^2\) into \(D(A_{11}^{\epsilon,\delta})\), the operator \(I-K^{\epsilon,\delta}\) preserves \(D(A_{11}^{\epsilon,\delta})\). Conversely, if \(V\in D(A_{11}^{\epsilon,\delta})\) and \(U=(I-K^{\epsilon,\delta})^{-1}V\), then \(U=V+K^{\epsilon,\delta}U\in D(A_{11}^{\epsilon,\delta})\). Thus \((I-K^{\epsilon,\delta})^{-1}\) also preserves the domain, and
\[
\left(S^{\epsilon,\delta}\right)^{-1}=\left(I-K^{\epsilon,\delta}\right)^{-1} \left( A_{11}^{\epsilon,\delta}\right)^{-1}
\]
is bounded  on \(L^2\).
Thus the product in \eqref{eq:K}, the factorization in \eqref{eq:schur}, and the block factorization \eqref{eq:block-factorization} are well-defined on their natural domains.
\end{remark}

\begin{remark}
Compared to the proof of a similar fact in \cite{GLLM}, this proof does not require asymptotic constancy of the coefficients, a relation such as $\epsilon\ll\delta$, spatial-eigenvalue calculations, an auxiliary scaling parameter, or exponential-dichotomy perturbation theory.   Neither it  requires the coefficient
functions $a_{\epsilon,\delta}$, $b_{\epsilon,\delta}$, $p_{\epsilon,\delta}$, and $q_{\epsilon,\delta}$ to converge
as either singular parameter tends to zero. Only the uniform bounds and damping condition in Assumptions~\ref{a:coefficients}--\ref{a:damping}, together with the slow-block resolvent estimate in
Corollary~\ref{a:resolvent}, are used. For the Rosenzweig–MacArthur problem, this gives an alternative to the large-\(|\lambda|\) argument in \cite{GLLM}. \end{remark}

\section{Extension to multicomponent systems \label{S:ext}}

The preceding results extend to systems in which the fast and slow
variables are vector-valued. Consider
\begin{align}
 \lambda U
 &=\epsilon U_{xx}+c_1U_x
   +\delta^{-1}A_{\epsilon,\delta}(x)U
   +\delta^{-1}B_{\epsilon,\delta}(x)W,
 \label{eq:multi-fast}\\
 \lambda W
 &=DW_{xx}+c_2W_x
   +P_{\epsilon,\delta}(x)U+Q_{\epsilon,\delta}(x)W,
 \label{eq:multi-slow}
\end{align}
where \(U\in\mathbb C^{d_1}\), \(W\in\mathbb C^{d_2}\),
\(c_1,c_2\in\mathbb R\), and
$
 D=\operatorname{diag}(\kappa_1,\ldots,\kappa_{d_2})$,
 $ \kappa_j>0$.
The matrix \(D\) is independent of \(\epsilon\) and \(\delta\).
%We use \(\kappa_j\) for its entries to distinguish them from the block dimensions \(d_1,d_2\).
  As in the scalar case,
\(0\leq\epsilon\leq\epsilon_0\) and \(0<\delta\leq\delta_0\),
with no restriction on their relative sizes.
The coefficient matrices have dimensions
\[
 A_{\epsilon,\delta}\in\mathbb R^{d_1\times d_1},\quad
 B_{\epsilon,\delta}\in\mathbb R^{d_1\times d_2},\quad
 P_{\epsilon,\delta}\in\mathbb R^{d_2\times d_1},\quad
 Q_{\epsilon,\delta}\in\mathbb R^{d_2\times d_2}.
\]
They are assumed measurable and uniformly bounded in operator norm,
independently of \(\epsilon,\delta\).

The scalar negativity condition in Assumption~\ref{a:damping} is replaced by
\begin{equation}
 \frac{A_{\epsilon,\delta}(x)+A_{\epsilon,\delta}(x)^*}{2}
 \leq-\nu I_{d_1}
 \label{eq:multi-damping}
\end{equation}
for almost every \(x\in\mathbb R\), where \(\nu>0\) is independent of
\(\epsilon,\delta\).  This condition implies that every eigenvalue of \(A_{\epsilon,\delta}\) has real part at most \(-\nu\), but is not equivalent to this condition.  Indeed, 
 if \(A_{\epsilon,\delta}v=\mu v\), \(v\neq0\), then, since \(\overline{v^*A_{\epsilon,\delta}v}=v^*A_{\epsilon,\delta}^*v\),
\[
\operatorname{Re}\mu\,\|v\|^2
=\operatorname{Re}(v^*A_{\epsilon,\delta}v)
=v^*\frac{A_{\epsilon,\delta}(x)+A_{\epsilon,\delta}(x)^*}{2} v
\leq-\nu\|v\|^2.
\]
Hence \(\operatorname{Re}\mu\leq-\nu\).

We define the  operators  
\begin{align}
 \mathcal A_{11}^{\epsilon,\delta}(\lambda)
 &=\epsilon\partial_x^2+c_1\partial_x
   +\delta^{-1}A_{\epsilon,\delta}(x)-\lambda I_{d_1},
 \label{eq:multi-A11}\\
 \mathcal A_{22}^{\epsilon,\delta}(\lambda)
 &=D\partial_x^2+c_2\partial_x
   +Q_{\epsilon,\delta}(x)-\lambda I_{d_2}.
 \label{eq:multi-A22}
\end{align}
%Differential terms act on vector-valued functions, with scalar coefficients acting componentwise. 
The domain of  the  slow-block  is
\(H^2(\mathbb R;\mathbb C^{d_2})\). The domain of the fast-block  is
\(H^2(\mathbb R;\mathbb C^{d_1})\) when \(\epsilon>0\),
\(H^1(\mathbb R;\mathbb C^{d_1})\) when \(\epsilon=0\) and \(c_1\neq0\),
and \(L^2(\mathbb R;\mathbb C^{d_1})\) when \(\epsilon=c_1=0\).

Condition~\eqref{eq:multi-damping} leads to  the analog of Lemma~\ref{lem:A11}.  To obtain a bound on  \( \|\mathcal A_{11}^{\epsilon,\delta}(\lambda)^{-1}\bigr\|\)
 we consider
\[
 -\operatorname{Re}
 \langle\mathcal A_{11}^{\epsilon,\delta}(\lambda)U,U\rangle =  -\operatorname{Re} \int_{\mathbb R}U(x)^* \left( \epsilon\partial_x^2+c_1\partial_x
   +\delta^{-1}A_{\epsilon,\delta}(x)-\lambda I_{d_1} \right) U(x) \,dx
 \] 
 When \(\epsilon=0\), the diffusion term is omitted; when also \(c_1=0\), only the multiplication-operator estimate is needed. In general, without the restriction on $\epsilon$ or $c_1$, 
 integration by parts gives
\[
-\operatorname{Re}\int_{\mathbb R}U^*U_{xx}\,dx
=\|U_x\|_2^2,
\qquad
\operatorname{Re}\int_{\mathbb R}U^*U_x\,dx
=\frac12\int_{\mathbb R}\partial_x|U|^2\,dx=0.
\]
Because \(c_1\) is real, the convection term therefore has zero real part. Consequently,
\begin{equation}\label{e:estm}
-\operatorname{Re}
\langle\mathcal A_{11}^{\epsilon,\delta}(\lambda)U,U\rangle
=\epsilon\|U_x\|_2^2
-\delta^{-1}\operatorname{Re}
  \int_{\mathbb R}U^*A_{\epsilon,\delta}U\,dx
+\operatorname{Re}\lambda\,\|U\|_2^2. %\\&\geq \epsilon\|U_x\|_2^2+\left(\frac{\nu}{\delta}+\operatorname{Re}\lambda\right) \|U\|_2^2.
\end{equation}
 %At \(\epsilon=0\), the derivative term on the right is omitted.

Indeed, the matrix inequality \eqref{eq:multi-damping} means that
\[
v^*\frac{A_{\epsilon,\delta}(x)+A_{\epsilon,\delta}(x)^*}{2}v
\leq -\nu |v|^2
\]
for every \(v\in\mathbb C^{d_1}\) and almost every
\(x\in\mathbb R\). Since
\[
\operatorname{Re}\bigl(v^*A_{\epsilon,\delta}(x)v\bigr)
=
v^*\frac{A_{\epsilon,\delta}(x)+A_{\epsilon,\delta}(x)^*}{2}v,
\]
taking \(v=U(x)\) and integrating yields
\[
-\delta^{-1}\operatorname{Re}
\int_{\mathbb R}U(x)^*A_{\epsilon,\delta}(x)U(x)\,dx
\geq \frac{\nu}{\delta}\|U\|_2^2.
\]
 Identity \eqref{e:estm} then imples 
\[
 -\operatorname{Re}
 \langle\mathcal A_{11}^{\epsilon,\delta}(\lambda)U,U\rangle
 \geq \epsilon\|U_x\|_2^2
       +\left(\frac{\nu}{\delta}+\operatorname{Re}\lambda\right)
        \|U\|_2^2\geq  \frac{\nu}{\delta} 
        \|U\|_2^2 .
\]

%The integration-by-parts identities hold on the stated Sobolev domains by approximation with smooth compactly supported functions.  

The coercivity and adjoint argument in Lemma~\ref{lem:A11} therefore extends directly to the vector-valued setting and yields invertibility with
\begin{equation}
 \bigl\|\mathcal A_{11}^{\epsilon,\delta}(\lambda)^{-1}\bigr\|
 \leq \delta/ \nu,
 \qquad \operatorname{Re}\lambda\geq0,
 \label{eq:multi-fast-inverse}
\end{equation}
including \(\epsilon=0\). %All inverse norms below are taken between the corresponding \(L^2\) spaces.

We next verify the matrix analogue of Corollary~\ref{a:resolvent}. Set
\[
 L_0=D\partial_x^2+c_2\partial_x,  \qquad \kappa_*=\min_{1\leq j\leq d_2}\kappa_j>0.
\]
The Fourier symbol of \(L_0\) is \(-D x^2+ic_2 x I_{d_2}\). Hence, whenever the inverse exists,
\begin{equation}
 \|(L_0-\lambda I_{d_2})^{-1}\|
 =\sup_{ x\in\mathbb R}\max_{1\leq j\leq d_2}
  1/|\lambda+\kappa_j x^2-ic_2 x|.
 \label{eq:multi-fourier}
\end{equation}
For \(\operatorname{Re}\lambda\geq0\),
\(|\lambda+\kappa_j x^2|\geq|\lambda|\).
If \(|c_2 x|\leq|\lambda|/2\), the triangle inequality gives
\[
 |\lambda+\kappa_j x^2-ic_2 x|\geq|\lambda|/2.
\]
Otherwise, when \(c_2\neq0\), the real part gives
\[
 |\lambda+\kappa_j x^2-ic_2 x|
 \geq\kappa_* x^2
 >\kappa_*|\lambda|^2/(4c_2^2)
 \geq|\lambda| /2
\]
provided \(|\lambda|\geq2c_2^2/\kappa_*\).
When \(c_2=0\), the first estimate applies for every \( x\).
Consequently, with
\[
 R_0=\max\{1,2c_2^2/\kappa_*\},
\]
the multiplier defines an inverse from \(L^2\)   into \(H^2\) and satisfies
\begin{equation}
 \|(L_0-\lambda I_{d_2})^{-1}\| \leq 2 / |\lambda|,
 \qquad \operatorname{Re}\lambda\geq0,\quad |\lambda|\geq R_0.
 \label{eq:multi-free-resolvent}
\end{equation}

Let \(Q_0\) be a uniform bound on \(\|Q_{\epsilon,\delta}\|_{L^\infty}\). The factorization
\[
 \mathcal A_{22}^{\epsilon,\delta}(\lambda)
 =\bigl[I+Q_{\epsilon,\delta}
             (L_0-\lambda I_{d_2})^{-1}\bigr]
    (L_0-\lambda I_{d_2})
\]
and a Neumann series yield
\begin{equation}
 \bigl\|\mathcal A_{22}^{\epsilon,\delta}(\lambda)^{-1}\bigr\|
 \leq C_{22}/ |\lambda|,
 \qquad \operatorname{Re}\lambda\geq0,\quad |\lambda|\geq R_{22},
 \label{eq:multi-slow-inverse}
\end{equation}
where, for example, one may take \(C_{22}=4\) and \(R_{22}=\max\{R_0,4Q_0\}\). Thus Corollary~\ref{a:resolvent} holds with constants independent of \(\epsilon,\delta\).

We obtain the following extension of Theorem \ref{thm:main}  for multicomponent eigenvalue problem  \eqref{eq:multi-fast}-\eqref{eq:multi-slow}. 

\begin{theorem}[Uniform spectral enclosure for multicomponent systems]
\label{thm:multi-enclosure}

Suppose that the coefficient matrices in
\eqref{eq:multi-fast}--\eqref{eq:multi-slow} are uniformly bounded
and satisfy~\eqref{eq:multi-damping}. Let
\[
 \|B_{\epsilon,\delta}\|_{L^\infty}\leq B_0,\qquad
 \|P_{\epsilon,\delta}\|_{L^\infty}\leq P_0,
 \qquad
 R_*=\max\left\{R_{22}, C_{22}B_0P_0/ \nu\right\}.
\]
Then the associated block operator is invertible whenever
\(\operatorname{Re}\lambda\geq0\) and \(|\lambda|>R_*\).
In particular, its spectrum in the closed right half-plane is
contained in a bounded region independent of both singular
parameters, including the zero-diffusion limit \(\epsilon=0\).
\end{theorem}

\begin{proof}
The estimates~\eqref{eq:multi-fast-inverse}
and~\eqref{eq:multi-slow-inverse} give
\[
 \left\|
  \mathcal A_{11}^{\epsilon,\delta}(\lambda)^{-1}
  \delta^{-1}B_{\epsilon,\delta}
  \mathcal A_{22}^{\epsilon,\delta}(\lambda)^{-1}
  P_{\epsilon,\delta}
 \right\|
 \leq C_{22}B_0P_0/ (\nu|\lambda|)<1.
\]
The Schur-complement argument of Theorem~\ref{thm:main}, with the domain interpretation of Remark~\ref{rem:domains}, now establishes invertibility of the full block operator.
\end{proof}

\section{Applications to singular reaction diffusion systems arising in mathematical biology \label{S:BioMod}}
%\subsection{The diffusive Rosenzweig-MacArthur model}

\subsection{Existence of fronts and verification of the spectral hypotheses}
\label{sec:ex-existence}

The spectral enclosure results above apply to prescribed coefficient
families and do not require a construction of the underlying fronts. However, we  now give sufficient conditions for a family of fronts to exist in a class of predator-prey models,  which includes Rosenzweig–MacArthur, Holling-Tanner  and some other well-known models,
then explain how the same construction can verify the uniform bounds on the 
coefficients and damping terms. The existence argument uses two
successive applications of geometric singular perturbation theory:
first to the reaction-scale parameter at zero prey diffusion, and then
to the diffusion parameter with the reaction-scale parameter fixed \cite{CGM}, \cite{GhazaryanManukianSurvey}.

We consider, cf. \cite{GLLM,CGM},
\begin{equation}
 u_t=\epsilon u_{zz}+\delta^{-1}f(u,w),\qquad
 w_t=w_{zz}+g(u,w),
 \label{eq:ex-pde}
\end{equation}
where \(u\in\R^{d_1}\), \(w\in\R^{d_2}\), \(\delta>0\),
and \(\epsilon\geq0\). 
The functions \(f\), \(g\) are real-valued and \(C^\infty\) on an
open neighborhood of the compact sets used below; global smoothness
on the entire population space is not required. We introduce  a wave speed parameter  \(c>0\).
In the traveling coordinate \(x=z-ct\),
the profile equations are
\begin{equation}
 0=\epsilon u''+cu'+\delta^{-1}f(u,w),\qquad
 0=w''+cw'+g(u,w),
 \label{eq:ex-profile}
\end{equation}
where the derivative is with respect to $x$. 

Assume that there are an open set \(V\subset\R^{d_2}\) and a
smooth function \(h_0:V\to\R^{d_1}\) such that
\begin{equation}
 f(h_0(w),w)=0.
 \label{eq:ex-branch}
\end{equation}
Only this selected branch of the zeroes of $f$  will be used.
Set
\[
 G_0(w)=g(h_0(w),w).
\]
Consider the following system which, as explained later in this section, is the reduced traveling-wave system,
\begin{equation}
 w'=v,\qquad v'=-cv-G_0(w).
 \label{eq:ex-reduced}
\end{equation}
Equivalently, \eqref{eq:ex-reduced} can be written as
\begin{equation}
 w''+cw'+G_0(w)=0,
 \label{eq:ex-reduced-scalar}
\end{equation}
which is the traveling-wave equation for the reaction--diffusion system
\begin{equation}
 w_t=w_{zz}+G_0(w).
 \label{eq:ex-reduced-scalar-pde}
\end{equation}
Sometimes, equation \eqref{eq:ex-reduced-scalar-pde} is informative and helps to understand the properties of the solution in the singular limit. 

We impose the following assumptions.

\begin{enumerate}
\item[(A1)] There is a nonconstant heteroclinic solution
\(\Gamma_0(x)=(w_0(x),v_0(x))\) of
\eqref{eq:ex-reduced} with
\[
 \Gamma_0(x)\longrightarrow q_\pm=(w_\pm,0)
 \quad\text{as }x\to\pm\infty.
\]
The closure of $\Gamma_0$ is contained in the interior of a compact
neighborhood \(\mathcal K\subset V\times\R^{d_2}\).
The projection of \(\mathcal K\) to \(V\) has a neighborhood
on which \(f,g,h_0\) have the stated $C^{\infty}$ regularity.

\item[(A2)] The selected critical branch of zeroes of $f$ is uniformly 
hyperbolic over \(\mathcal K\): there is a \(\kappa>0\) such that
\begin{equation}
 |\operatorname{Re}\mu|\geq\kappa
 \quad\text{for every }
 \mu\in\spec ( f_u(h_0(w),w)),\quad (w,v)\in\mathcal K.
 \label{eq:ex-normal}
\end{equation}
The neighborhood \(\mathcal K\)  may be chosen within one component on which
the numbers of stable and unstable normal directions are constant; $f_u=\partial f / \partial u$.

\item[(A3)]  Equilibria  \(q_\pm\) 
of \eqref{eq:ex-reduced} are hyperbolic; moreover,  their  unstable and stable manifolds  
intersect transversely along the chosen orbit $\Gamma_0$: 
\begin{equation}
 T_{\Gamma_0(x)}W^u(q_-)
 +T_{\Gamma_0(x)}W^s(q_+)=\R^{2d_2}.
 \label{eq:ex-transversality}
\end{equation}
It suffices to check this identity at one finite point of
the orbit.
\end{enumerate}

The linearization  needed to describe the hyperbolicity of $q_{\pm}$  in (A3) is
\begin{equation}
 J_{\mathrm{red}}(w_\pm)=
 \begin{pmatrix}
 0&I_{d_2}\\
 -DG_0(w_\pm)&-cI_{d_2}
 \end{pmatrix}.  \label{eq:ex-red-jacobian}
\end{equation}
 Here $DG_0$ is computed as
\begin{equation}
 DG_0=g_w+g_u \,Dh_0(w)=g_w-g_u (f_u)^{-1} 
  f_w,
 \label{DG0}
\end{equation}
where the derivatives in the last expression are evaluated
at \((h_0(w),w)\). Indeed, differentiating
\eqref{eq:ex-branch} gives
\[
 Dh_0(w)=-(f_u(h_0(w),w))^{-1}f_w(h_0(w),w).
\]
In particular, the hyperbolicity  of $q_{\pm}$ in (A3) implies that
\(DG_0(w_\pm)\) is invertible.

%\subsection{Zero diffusion \label{S:42}}

We now set \(\epsilon=0\) in \eqref{eq:ex-profile}. With \(v=w'\),
the resulting slow system is
\begin{equation}
 \delta u'=-c^{-1}f(u,w),\qquad
 w'=v,\qquad v'=-cv-g(u,w).
 \label{eq:ex-delta-slow}
\end{equation}
Introducing \(\zeta=x/\delta\) gives the equivalent fast system,  where $\,\,\dot{} = d/d\zeta$,
\begin{equation}
 \dot u=-c^{-1}f(u,w),\qquad
 \dot w=\delta v,\qquad
 \dot v=\delta[-cv-g(u,w)].
 \label{eq:ex-delta-fast}
\end{equation}
Systems \eqref{eq:ex-delta-slow} and \eqref{eq:ex-delta-fast} have the same oriented orbits, with different
parametrizations. At \(\delta=0\), the fast system has the
critical manifold
\[
 \mathcal M_0=\{(h_0(w),w,v):(w,v)\in\mathcal K\}.
\]
Its tangent eigenvalues are zero, and its normal eigenvalues
are those of \(-c^{-1}f_u(h_0(w),w)\). Thus (A2) supplies
the normal hyperbolicity needed for Fenichel theory, cf. \cite{Fenichel1979, Jones1995, Kuehn, Szmolyan1991}.
All assertions below are local to a compact neighborhood of
the chosen orbit, with the usual extension or cutoff near
the boundary of that neighborhood.

For sufficiently small \(\delta>0\), Fenichel theory gives
a locally invariant slow manifold 
\begin{equation}
 \mathcal M_\delta
 =\{(h_\delta(w,v),w,v):(w,v)\in\mathcal K\},
 \qquad h_\delta=h_0+O(\delta) \,\text{ as }\, \delta\to 0  \, \text{ in }C^1\text{- norm}.
 \label{eq:ex-delta-manifold}
\end{equation}
Here the graph is considered on a slightly smaller compact
neighborhood if necessary. %The dependence on both \(w\) and \(v\) is essential. In slow time, its invariance equation is
%\begin{equation} \delta\left[D_wh_\delta\,v+  D_vh_\delta\{-cv-g(h_\delta,w)\}\right]  =-c^{-1}f(h_\delta,w). \label{eq:ex-invariance}\end{equation}
%For example, whenever a first-order parameter expansion is used,
%\[ h_\delta(w,v)=h_0(w)+\delta h_1(w,v)+O(\delta^2),\qquad h_1=-c\,f_u(h_0(w),w)^{-1}Dh_0(w)v.\]
%Thus \(\mathcal M_\delta\) need not retain the cylindrical structure of \(\mathcal M_0\).
  The restricted slow flow on \(\mathcal M_\delta\), expressed
in its \((w,v)\)-coordinates, is
\begin{equation}
 w'=v,\qquad
 v'=-cv-g(h_\delta(w,v),w).
 \label{eq:ex-restricted}
\end{equation}
It is a \(C^1\)-small regular perturbation of
\eqref{eq:ex-reduced}. We use the slow parametrization here:
the restricted fast vector field is multiplied by \(\delta\)
and becomes identically zero at \(\delta=0\).

\begin{lemma}[Persistence of the rest states]
\label{lem:ex-fixed-states}
Under (A1)--(A3), for all sufficiently small \(\delta>0\),
the points
$
 p_\pm=(h_0(w_\pm),w_\pm,0)
$
belong to \(\mathcal M_\delta\) and are equilibria of
\eqref{eq:ex-delta-slow}. They are hyperbolic for the
restricted slow flow.
\end{lemma}

\begin{proof}
The vector fields in \eqref{eq:ex-restricted} are \(C^1\)-close
to the reduced vector field, so each hyperbolic equilibrium
\(q_\pm\) has a unique nearby hyperbolic continuation
\((w_{\pm,\delta},0)\). By local invariance, the lifted  by means of $h_\delta$ point
$
 (h_\delta(w_{\pm,\delta},0),w_{\pm,\delta},0)
$
is also an equilibrium of the full slow system.
It therefore satisfies \(f(u,w)=0\) and \(g(u,w)=0\).

To identify the continued equilibrium, consider the
Jacobian of the reaction map $(u,w)\mapsto(f(u,w),g(u,w))$
at either original rest state:
\[
 J_\pm
=
\begin{pmatrix}
f_u & f_w\\
g_u & g_w
\end{pmatrix}_{(u_\pm,w_\pm)}.
\]
By (A2), the block $f_u$ is invertible. Differentiating
$f(h_0(w),w)=0$ gives
\[
Dh_0(w)=-(f_u)^{-1}f_w.
\]
Consequently, the Schur complement of $f_u$ in
$ J_\pm$ is
\[
S_\pm
:=g_w-g_u (f_u)^{-1}f_w
=DG_0(w_\pm).
\]
This matrix is invertible by (A3). Indeed, if
$S_\pm z=0$ for some $z\neq0$, then
\[
J_{red}(w_\pm)
\begin{pmatrix}z\\0\end{pmatrix}
=
\begin{pmatrix}0\\-S_\pm z\end{pmatrix}
=0,
\]
contradicting hyperbolicity of the reduced equilibrium $q_{\pm}$ in (A3).
The block factorization
\[
 J_\pm
=
\begin{pmatrix}
I_{d_1}&0\\
g_u f_u^{-1}&I_{d_2}
\end{pmatrix}
\begin{pmatrix}
f_u&f_w\\
0&S_\pm
\end{pmatrix}
\]
therefore shows that $ J_\pm$ is invertible.
All derivatives in this factorization are evaluated at
$(u_\pm,w_\pm)$.

By the inverse function theorem, $(u_\pm,w_\pm)$ is
the unique zero of $(f,g)$ in a sufficiently small
neighborhood. The continued equilibrium constructed
above lies in this neighborhood and satisfies the same
parameter-independent equations $f(u,w)=g(u,w)=0$. It must
therefore coincide with the original equilibrium.
Thus
\[
h_\delta(w_\pm,0)=h_0(w_\pm)=u_\pm,
\]
and the rest states remain fixed.
\end{proof}

\begin{theorem}[Fronts at zero diffusion]
\label{thm:ex-zero-diffusion}
Under (A1)--(A3), there is a \(\delta_0>0\) such that for
each \(0<\delta<\delta_0\), system
\eqref{eq:ex-profile} with \(\epsilon=0\) has a front with the rest states 
\[
 (u_-,w_-)=(h_0(w_-),w_-) \,\,
 \text{at $-\infty\,\,\,$  and }\,\,\,
 (u_+,w_+)=(h_0(w_+),w_+)  \,\,\text{at $\infty$.}
\]
\end{theorem}
%The profiles and their derivatives remain in a fixed compact neighborhood independent of \(\delta\).

\begin{proof}
The corresponding orbit lies in \(\mathcal M_\delta\) and arises from a transverse intersection for its restricted
slow flow. Indeed, we use the graph coordinates to identify the restricted systems
with vector fields on a fixed neighborhood in
\(\R^{2d_2}\). Hyperbolicity of the equilibria and the
parameter-dependent stable-manifold theorem give nearby
local stable and unstable manifolds, with the same dimensions
as for \eqref{eq:ex-reduced}. We propagate suitable local
pieces for finite slow times to a neighborhood of a chosen
point \(\Gamma_0(0)\). These pieces are \(C^1\)-close to
the corresponding pieces at \(\delta=0\).
The transverse intersection in
\eqref{eq:ex-transversality} therefore persists, producing
a  heteroclinic orbit of \eqref{eq:ex-restricted}.
Lemma~\ref{lem:ex-fixed-states} identifies its equilibria.
Lifting the orbit by \(h_\delta\) gives the required profile. 
This is the standard reduced transverse-connection persistence
argument; see \cite{Fenichel1979, Jones1995, Kuehn, Szmolyan1991}.
%The construction uses a fixed compact neighborhood of the middle part of the singular connection, together with fixed small neighborhoods of its hyperbolic endpoints. The continued connecting orbit stays in their union. This gives the asserted uniform compact containment.
\end{proof}

%No assumption that all normal directions are attracting or all are repelling is needed: normal hyperbolicity may be of saddle type.  The stable and unstable manifolds used in the proof are those of the restricted slow flow.

\begin{remark}[Transversality and uniqueness]
At a  connection point, the tangent to the orbit vector belongs to
both invariant-manifold tangent spaces. Hence
\[
 \dim W^u(q_-)+\dim W^s(q_+)\geq2d_2+1.
\]
If this equality holds, the intersection  of the tangent manifolds near the chosen orbit
is one-dimensional, giving local uniqueness of the front  up to translation.
No global uniqueness is asserted. In particular, a planar
saddle-to-saddle connection  $\Gamma_0$ is not transverse in the plane
at a fixed speed. Such connections generally require an
additional parameter-unfolding  hypothesis (with respect to $c$)  and are not covered
by (A3).
\end{remark}

%\subsection{Positive diffusion}\label{sec:ex-positive-diffusion}

For fixed \(0<\delta<\delta_0\), introduce \(p=u'\).
The full traveling-wave system is
\begin{eqnarray}
 &u'=p, &\epsilon p'=-cp-\delta^{-1}f(u,w), \label{eq:ex-epsilon-slow1}\\
 &w'=v,  &v'=-cv-g(u,w).
 \label{eq:ex-epsilon-slow2}
\end{eqnarray}
For the fast coordinate \(s=x/\epsilon\), the system \eqref{eq:ex-epsilon-slow1}-\eqref{eq:ex-epsilon-slow2}
at \(\epsilon=0\) reads
\begin{equation}
 \dot u=0, \quad \dot p=-cp-\delta^{-1}f(u,w), \quad \dot w=0,  \quad \dot v=-0, \label{eq:ex-epsilon-fast}
\end{equation}
where the derivative is with respect to $s$. 
The system \eqref{eq:ex-epsilon-fast} has critical manifold
\begin{equation}
 \mathcal N_{0,\delta}
 =\{(u,p,w,v): p= H_{0,\delta} = -f(u,w)/(c\delta)\},
 \label{eq:ex-epsilon-critical}
\end{equation}
which is normally hyperbolic because it has $d_1$ negative eigenvalues $-c$ in the transverse to the $ \mathcal N_{0,\delta}$ directions. 
 The flow on  $\mathcal N_{0,\delta}$, in coordinates
\((u,w,v)\), is exactly the flow generated by  \eqref{eq:ex-delta-slow}. For sufficiently small $\epsilon$, by Fenichel theory, there exist a 
a locally invariant  manifold  of  \eqref{eq:ex-pde}  of the form
\begin{equation}
\mathcal N_{\epsilon,\delta}
 =\{(u,p,w,v):p=H_{\epsilon,\delta}(u,w,v)=  -f(u,w)/(c\delta) +O(\epsilon)\}, \label{eq:ned}
\end{equation}
where 
$ H_{\epsilon,\delta} \to H_{0,\delta}$   as $ \epsilon \to 0$  in  $C^1$- norm.

\begin{theorem}[Successive-parameter existence]
\label{thm:ex-positive-diffusion}
Under (A1)-(A3), after decreasing \(\delta_0\) if necessary,
for every \(0<\delta<\delta_0\) there is an
\(\epsilon_0(\delta)>0\) such that for
\(0\leq\epsilon<\epsilon_0(\delta)\),
\eqref{eq:ex-pde} has a translationally invariant family of traveling fronts that move with  speed \(c\)
with the rest states \((u_-,w_-)\) and \((u_+,w_+)\).
The constructed fronts, including the zero-diffusion fronts,
can be chosen so that their \((u,w,w')\)-orbits remain
in one fixed compact neighborhood of the singular
orbit lifted by $ H_{\epsilon,\delta}$.
\end{theorem}

\begin{proof}
We fix a sufficiently small \(\delta>0\). When $\epsilon=0$, there exists a heteroclinic orbit on  \(\mathcal N_{0,\delta}\). We  then apply Fenichel theory  to lift the local manifold near that orbit into the $(u,p,w,v)$-space by means of $H_{\epsilon,\delta}$ and  
 obtain a locally invariant set
\(\mathcal N_{\epsilon,\delta}\) close to
\(\mathcal N_{0,\delta}\). Its induced vector field in
\((u,w,v)\)-coordinates is a \(C^1\)-small regular
perturbation of \eqref{eq:ex-delta-slow}, with constants
allowed to depend on the fixed \(\delta\).

The manifold \(\mathcal M_\delta\) is itself normally
hyperbolic for \eqref{eq:ex-delta-slow}. Persistence under
this regular perturbation gives, within
\(\mathcal N_{\epsilon,\delta}\), a locally invariant
\(2d_2\)-dimensional manifold continuing
\(\mathcal M_\delta\). In graph coordinates, its restricted
flow is \(C^1\)-close to
\eqref{eq:ex-restricted}. The hyperbolic equilibria and
their transverse connecting intersection therefore persist
once more.

The full equilibrium equations remain \(p=v=0\),
\(f(u,w)=g(u,w)=0\). 
Lemma~\ref{lem:ex-fixed-states} shows that the continued
rest states in the singular limits are exactly the  rest states of the  system \eqref{eq:ex-epsilon-slow1} - \eqref{eq:ex-epsilon-slow2}.
For each fixed \(\delta\), choose \(\epsilon_0(\delta)\)
small enough so  that the projected orbit remains in the fixed
compact neighborhood used in
Theorem~\ref{thm:ex-zero-diffusion}. This gives uniform
compact containment for the successive-parameter family of fronts.
\end{proof}

\begin{remark} 
%The theorem asserts existence for \(0<\delta<\delta_0\) and \(0\leq\epsilon<\epsilon_0(\delta)\).
%It does not give an existence region with independently chosen upper bounds on the two parameters, nor a specified rate for \(\epsilon_0(\delta)\).
%All fronts occur together with their spatial translations.
No nonnegativity assertion on the front components  is assumed;  if a rest state
has zero components, positivity of nearby fronts requires
additional information.
\end{remark}

\subsection{The connection to the uniform spectral bound} \

Normal hyperbolicity is sufficient for the existence
construction, but the eigenvalue estimates for the fast
linearized block uses a stronger assumption.
Let
\[
 \mathcal C_0=
 \overline{\{(h_0(w_0(x)),w_0(x)):x\in\R\}}
\]
be the compact singular front curve in  $(u,w)$ space.

\begin{corollary}[Uniform spectral enclosure along the constructed fronts]
\label{cor:ex-enclosure}
Assume (A1)--(A3) and, in addition, that for some \(\nu>0\),
\begin{equation}
 \frac{f_u(u,w)+f_u(u,w)^*}{2}
 \leq-2\nu I_{d_1}
 \qquad\text{for every }(u,w)\in\mathcal C_0.
 \label{eq:ex-dissipation}
\end{equation}
After decreasing the parameter thresholds, there is a
radius \(R>0\), independent of \(\epsilon,\delta\) in
the constructed family, such that for \eqref{eq:ex-pde} the linearized  operator 
about each front has no spectrum in the set 
\[
 \{\lambda\in\C:\operatorname{Re}\lambda\geq0,\ |\lambda|>R\}.
\]
The conclusion includes \(\epsilon=0\).
\end{corollary}

\begin{proof}
By compactness and continuity, \eqref{eq:ex-dissipation}
implies
\[
 \frac{f_u(u,w)+f_u(u,w)^*}{2}\leq-\nu I_{d_1}
\]
on a fixed neighborhood of \(\mathcal C_0\).
The construction  of the heteroclinic orbits by  successive in $\delta$ and $\epsilon$ persistence  argument in Theorem~\ref{thm:ex-positive-diffusion}  places the
projected heteroclinic orbits in this neighborhood after
decreasing \(\delta_0\) and \(\epsilon_0(\delta)\).
Smoothness on a fixed compact neighborhood also gives
uniform bounds on all four linearization coefficients.
Writing
\[
 A=f_u(u_f,w_f),\quad B=f_w(u_f,w_f),\quad
 P=g_u(u_f,w_f),\quad Q=g_w(u_f,w_f),
\]
the spectral problem is
\begin{align*}
 \lambda U&=\epsilon U''+cU'
             +\delta^{-1}AU+\delta^{-1}BW,\\
 \lambda W&=W''+cW'+PU+QW.
\end{align*}
Let \(B_0,P_0,Q_0\) be uniform \(L^\infty\) bounds on
\(B,P,Q\). The fast-block coercivity and adjoint argument  in  Lemma~\ref{lem:A11}  gives (cf. \eqref{eq:multi-A11}-\eqref{eq:multi-A22})
\[
 \|\mathcal A_{11}(\lambda)^{-1}\|\leq\delta/\nu,
 \qquad \operatorname{Re}\lambda\geq0.
\]
The componentwise Fourier multiplier for
\(L_0=\partial_x^2+c\partial_x\), followed by the bounded
perturbation \(Q\), gives
\[
 \|\mathcal A_{22}(\lambda)^{-1}\|
 \leq 4/ |\lambda|,
 \qquad \operatorname{Re}\lambda\geq0,\quad
 |\lambda|\geq R_{22}:=\max\{1,2c^2,4Q_0\}.
\]
Thus the multicomponent spectral enclosure  proved in Theorem~\ref{thm:multi-enclosure}  applies.
Specifically, the Schur complement satisfies
\[
 \bigl\|
 \mathcal A_{11}^{-1}\delta^{-1}B
 \mathcal A_{22}^{-1}P
 \bigr\|
 \leq 4B_0P_0/ (\nu|\lambda|)<1
\]
whenever
\[
 |\lambda|>R:=\max\{R_{22},4B_0P_0/\nu\}.
\]
The diagonal inverses and the Schur complement therefore
give an inverse of the full linearized operator.
The operator domains are \(H^2\times H^2\) for
\(\epsilon>0\) and \(H^1\times H^2\) for \(\epsilon=0\),
with the appropriate vector-valued spaces.
\end{proof}

The existence theorem permits normally attracting, normally repelling, and saddle-type critical manifolds. The additional Hermitian-part condition in Corollary~\ref{cor:ex-enclosure} is sufficient for the uniform eigenvalue estimate and is stronger than requiring the eigenvalues of \(f_u\) to have negative real parts. The spectral estimate is uniform on the front family; it does not enlarge its existence region and does not by itself establish spectral or nonlinear stability.

\subsection{The diffusive Rosenzweig--MacArthur model}
\label{subsec:RM-application}

We consider the rescaled version of the  diffusive Rosenzweig--MacArthur model used in \cite{GLLM,CGM}:
\begin{align}
 u_t&=\epsilon u_{zz}
 +\delta^{-1}\left(u(1-u)-\frac{uw}{1+u}\right),
 \label{eq:RM-pde-u}\\
 w_t&=w_{zz}+\frac{w(u-\alpha)}{\eta+u},
 \label{eq:RM-pde-w}
\end{align}
where \(0<\alpha<1\) and \(\eta>0\). We fix
\(
 c>2\sqrt{(1-\alpha)/ (1+\eta)}.
\)
The construction in \cite[Section~3]{CGM} is an instance of the successive reductions described in
Sections~\ref{sec:ex-existence}. We  here give the reduced equations and check the hypotheses.

The reaction functions are
\[
 f(u,w)=u\left(1-u-\frac{w}{1+u}\right),
 \qquad
 g(u,w)=\frac{w(u-\alpha)}{\eta+u}.
\]
Away from \(u=0\), the equation \(f(u,w)=0\) gives \(w=1-u^2\). We use its positive branch
\begin{equation}
 u=h_0(w):=\sqrt{1-w},
 \qquad 0\leq w\leq w_*:=1-\alpha^2.
 \label{eq:RM-critical-branch}
\end{equation}
Since \(w_*<1\), \(h_0\) is smooth on an open interval containing \([0,w_*]\). With \(v=w'\), the critical manifold at \(\epsilon=\delta=0\) is
\[
 \mathcal M_0=\{(\sqrt{1-w},w,v):w<1\},
\]
restricted to a compact neighborhood of the orbit below.
The reduced system is
\begin{equation}
 w'=v,\qquad
 v'=-cv-G_0(w),\qquad
 G_0(w)=
 \frac{w(\sqrt{1-w}-\alpha)}{\eta+\sqrt{1-w}}.
 \label{eq:RM-reduced}
\end{equation}
Equivalently, the reduced profile satisfies
$
 w''+cw'+G_0(w)=0$, which is 
the traveling-wave equation for \(w_t=w_{zz}+G_0(w)\).
The function \(G_0\) has zeros at \(0\) and \(w_*\),
is positive on \((0,w_*)\), and satisfies
\begin{equation}
 G_0'(0)=\frac{1-\alpha}{1+\eta}>0,\qquad
 G_0'(w_*)=-\frac{1-\alpha^2}{2\alpha(\eta+\alpha)}<0.
 \label{eq:RM-reduced-derivatives}
\end{equation}
Moreover, \(G_0''(w)<0\) on \([0,w_*]\), as checked
in \cite[Lemma~2]{CGM}. The Fisher--KPP front therefore
gives a monotone heteroclinic of \eqref{eq:RM-reduced}
from \(q_-=(w_*,0)\) to \(q_+=(0,0)\).
The trapping-region argument in \cite[Lemma~2]{CGM} places the
orbit in the bounded triangle
\[
 0\leq w\leq w_*,
 \qquad -\frac c2w\leq v\leq0.
\]
The orbit and its endpoints thus have a compact
neighborhood of the type required in (A1).

The eigenvalues at either reduced equilibrium are
the roots of
$
 \mu^2+c\mu+G_0'(w_\pm)=0$. 
By \eqref{eq:RM-reduced-derivatives}, \(q_-\) is a
hyperbolic saddle, whereas \(q_+\) is a hyperbolic
stable node for the stated choice of \(c\).
Since \(W^s(q_+)\) is two-dimensional, its intersection
with the one-dimensional \(W^u(q_-)\) along the
connection is transverse. Thus (A3) follows here
from the scalar Fisher--KPP structure.

To check (A2), calculate on the selected in \eqref{eq:RM-critical-branch} branch
\begin{equation}
 f_u(u,1-u^2)
 =1-2u-\frac{1-u^2}{(1+u)^2}
 =-\frac{2u^2}{1+u}
 \leq-\frac{2\alpha^2}{1+\alpha}
 \leq-\alpha^2,
 \quad \alpha\leq u\leq1.
 \label{eq:RM-critical-damping}
\end{equation}

The transversal eigenvalue of the $\delta$-layer problem is
\[
\mu^*(u)
=-c^{-1}f_u(u,1-u^2)
=2u^2/(c(1+u)).
\]
Along the singular orbit, $\alpha\leq u\leq1$, so
$
\mu^*(u)\geq
\kappa_0:=2\alpha^2 / (c(1+\alpha))>0$.
Thus the transversal eigenvalue is separated from the imaginary
axis by at least $\kappa_0$, uniformly along the orbit
and at its limiting equilibria. The corresponding portion
of $\mathcal M_0$ is therefore normally hyperbolic and
repelling. By continuity and compactness of the closure
of the orbit with its rest states, this lower bound can be replaced by
$\kappa_0/2$ on a sufficiently small neighborhood within
$\mathcal M_0$.

The existence theorems of Section~\ref{sec:ex-existence}  now apply.
In the notation of \cite[Theorem~1]{CGM}, there is a \(\delta_0=\delta_0(\alpha,\eta,c)>0\) such that for every \(0<\delta<\delta_0\) there is an \(\epsilon_0=\epsilon_0(\alpha,\eta,c,\delta)>0\)
for which fronts exist whenever \(0\leq\epsilon<\epsilon_0\).  We use notation $(u_f,w_f)$  for the front. The fronts satisfy boundary conditions
\begin{equation} \lim_{x\to-\infty}(u_f(x),w_f(x))=(\alpha,1-\alpha^2), \qquad \lim_{x\to+\infty}(u_f(x),w_f(x))=(1,0). \label{eq:RM-front-limits} \end{equation}
The positive-diffusion existence and positivity assertions are proved in \cite{CGM}; the intermediate \(\epsilon=0\) fronts arise in the same construction.

We next obtain bounds on the linearization coefficients. On the singular front, we have 
$ \alpha\leq u_0(x)\leq1$, $\,\, 0\leq w_0(x)\leq1-\alpha^2$. 
The persistence construction keeps the perturbed orbits
in a fixed neighborhood of this compact curve.
Together with positivity of the fronts, this implies,
after decreasing the parameter thresholds, that  we have 
$ u_f(x)\geq\alpha/ 2$, $ 0<w_f(x)\leq 2$.

Also \(u_f(x)\leq1\): if \(u_f\) exceeded \(1\),
its limits would force an interior maximum above \(1\).
At such a point \(u_f'=0\), \(u_f''\leq0\), and
\[
 f(u_f,w_f)
 =u_f\left(1-u_f-\frac{w_f}{1+u_f}\right)<0,
\]
contradicting the first profile equation.
This argument applies also at \(\epsilon=0\).
These are the uniform profile bounds recorded
in \cite[Lemmas~1 and~2]{GLLM}.

Linearization  of \eqref{eq:RM-pde-u}-\eqref{eq:RM-pde-w} in the moving coordinate \(x=z-ct\) gives
\begin{align}
 \lambda U
 &=\epsilon U_{xx}+cU_x+
 \delta^{-1}\left(1-2u_f-\frac{w_f}{(1+u_f)^2}\right)U
 -\delta^{-1}\frac{u_f}{1+u_f}W,
 \label{eq:RM-eigen-u}\\
 \lambda W
 &=W_{xx}+cW_x+
 \frac{(\eta+\alpha)w_f}{(\eta+u_f)^2}U
 +\frac{u_f-\alpha}{\eta+u_f}W.
 \label{eq:RM-eigen-w}
\end{align}
Thus \(c_1=c_2=c\), and the coefficients in
\eqref{eq:U}--\eqref{eq:W} are
\begin{equation}
 a_{\epsilon,\delta}
 =1-2u_f-\frac{w_f}{(1+u_f)^2},\,\,\,\,\,\,\,
  b_{\epsilon,\delta}=-\frac{u_f}{1+u_f},\,\,\,\,\,\,\,
 p_{\epsilon,\delta}
 =\frac{(\eta+\alpha)w_f}{(\eta+u_f)^2},\,\,\,\,\,\,\,
  q_{\epsilon,\delta}=\frac{u_f-\alpha}{\eta+u_f}.
 \label{eq:RM-coeff-fast}
\end{equation}
%\begin{equation}  \begin{aligned}  a_{\epsilon,\delta} &=1-2u_f-\frac{w_f}{(1+u_f)^2}, & b_{\epsilon,\delta}=-\frac{u_f}{1+u_f},\\  p_{\epsilon,\delta}  &=\frac{(\eta+\alpha)w_f}{(\eta+u_f)^2},  & q_{\epsilon,\delta}=\frac{u_f-\alpha}{\eta+u_f}.  \end{aligned}  \label{eq:RM-coeff-fast} \end{equation}
The profile bounds give the following pointwise estimates:
\begin{align*}
 &|a_{\epsilon,\delta}(x)|
 \leq |1-2u_f(x)|
       +\frac{w_f(x)}{(1+u_f(x))^2}
 \leq1+2=3,
& |b_{\epsilon,\delta}(x)|
 =\frac{u_f(x)}{1+u_f(x)}\leq\frac12,\\
 &|q_{\epsilon,\delta}(x)|
 \leq\frac{u_f(x)+\alpha}{\eta+u_f(x)}
 \leq\frac{1+\alpha}{\eta+\alpha/2}, &|p_{\epsilon,\delta}(x)|
 \leq\frac{2(\eta+\alpha)}{(\eta+\alpha/2)^2}.
\end{align*}
Taking suprema in $x$ verifies Assumption~\ref{a:coefficients}
with constants independent of \(\epsilon,\delta\):
\[
 A=3,\qquad B_0=\frac12,\qquad
 P_0=\frac{2(\eta+\alpha)}{(\eta+\alpha/2)^2},
 \qquad Q_0=\frac{1+\alpha}{\eta+\alpha/2}.
\]

For the uniform negative bound in Assumption 2, let \(\mathcal C_0\)
be the compact singular front curve, including its endpoints.
Estimate \eqref{eq:RM-critical-damping} gives
\(f_u\leq-\alpha^2\) on \(\mathcal C_0\).
Choose a fixed neighborhood of \(\mathcal C_0\) on which
\[
 f_u(u,w)=1-2u-\frac{w}{(1+u)^2}
 \leq-\alpha^2/2.
\]
The perturbed orbits representing the  fronts lie in this neighborhood
for sufficiently small \(\delta\) and then sufficiently
small \(\epsilon\). Hence
\begin{equation}
 a_{\epsilon,\delta}(x)\leq-\nu,\qquad
 \nu=\alpha^2/2,\quad \text{ where } x\in\mathbb R.
 \label{eq:RM-uniform-damping}
\end{equation}
This verifies Assumption~\ref{a:damping} and is the
scalar form of the condition used in
Corollary~\ref{cor:ex-enclosure}.
The same estimate is established in
\cite[Lemmas~3 and~4]{GLLM} by substituting the
critical-manifold relation into \(f_u\). In fact, if
$
 r_{\epsilon,\delta}(x)
 :=w_f(x)-(1-u_f(x)^2),
$
then the  identity
\[
 a_{\epsilon,\delta}(x)
 =-\frac{2u_f(x)^2}{1+u_f(x)}
  -\frac{r_{\epsilon,\delta}(x)}{(1+u_f(x))^2}
\]
shows how the manifold approximation gives the bound \eqref{eq:RM-uniform-damping}.
At \(\epsilon=0\), the residual $r_{\epsilon,\delta}$ tends to zero uniformly as \(\delta\to0\). For each fixed \(\delta>0\), persistence
with respect to \(\epsilon\) keeps the  fronts with $0<\epsilon\ll 1$ close to the corresponding  front with $\epsilon=0$.
The residual is therefore uniformly small after choosing \(\delta\) sufficiently small and then \(\epsilon<\epsilon_0(\delta)\).

Finally,
$
 A_{22}^{\epsilon,\delta}(\lambda)
 =\partial_x^2+c\partial_x
  +q_{\epsilon,\delta}(x)-\lambda$.
The Fourier multiplier for \(L_0=\partial_x^2+c\partial_x\)
and the bound \(\|q_{\epsilon,\delta}\|_\infty\leq Q_0\)
give the estimate in Corollary~\ref{a:resolvent}.
More explicitly,
\[
 \|(L_0-\lambda)^{-1}\|\leq 2/ |\lambda|,
 \qquad \operatorname{Re}\lambda\geq0,\quad
 |\lambda|\geq\max\{1,2c^2\}.
\]
The factorization
$
 A_{22}^{\epsilon,\delta}(\lambda)
 =\bigl[I+q_{\epsilon,\delta}(L_0-\lambda)^{-1}\bigr]
   (L_0-\lambda)
$
then yields, by a Neumann series,
\[
 \|A_{22}^{\epsilon,\delta}(\lambda)^{-1}\|
 \leq 4/|\lambda|,
 \qquad
 \operatorname{Re}\lambda\geq0,\quad
 |\lambda|\geq R_{22}:=\max\{1,2c^2,4Q_0\}.
\]
Theorem~\ref{thm:main} therefore gives invertibility of
the full linearized operator whenever
\[
 \operatorname{Re}\lambda\geq0,\qquad
 |\lambda|>R_*:=\max\{R_{22},4B_0P_0/\nu\}.
\]
The radius $R_*$ is independent of \(\epsilon,\delta\) over
the front family constructed above, including
\(\epsilon=0\). The existence range remains
\(0<\delta<\delta_0\),
\(0\leq\epsilon<\epsilon_0(\delta)\).

\subsection{The diffusive Holling--Tanner model}
\label{subsec:Holling-Tanner}

We consider the rescaled version  of the Holling--Tanner model
used in \cite[Section~6]{CGM}:
\begin{align}
 u_t&=\epsilon u_{zz}
 +\delta^{-1}\left(u(1-u)-\frac{uw}{1+u}\right),
 \label{eq:HT-pde-u}\\
 w_t&=w_{zz}+w\left(1-\frac{\beta w}{u}\right),
 \label{eq:HT-pde-w}
\end{align}
where \(\beta>0\). We fix \(\beta>0\) and \(c>2\).
The prey reaction term is the same as in
Section~\ref{subsec:RM-application}, while the predator
reaction term  is
$
 g(u,w)=w\left(1-\frac{\beta w}{u}\right).
$
The coexistence equilibrium is \((u_*,w_*)\), where
\begin{equation}
 u_*=\left(\sqrt{1+4\beta^2}-1\right)/ (2\beta),
 \qquad
 w_*=u_*/ \beta=1-u_*^2.
 \label{eq:HT-coexistence}
\end{equation}
In particular, \(0<u_*<1\) and \(0<w_*<1\).
The other rest state of interest is \((1,0)\).

On the positive branch of the solutions to  \(f(u,w)=0\),
\begin{equation}
 u=h_0(w)=\sqrt{1-w},\quad
 0\leq w\leq w_*,
 \quad\text{equivalently}\quad
 w=1-u^2,\quad u_*\leq u\leq1.
 \label{eq:HT-critical-branch}
\end{equation}
Since \(w_*<1\)  by \eqref{eq:HT-coexistence}, the branch is smooth on an open
interval containing \([0,w_*]\).
At \(\epsilon=\delta=0\), the critical manifold is
$ \mathcal M_0=\{(\sqrt{1-w},w,v):w<1\}$, 
restricted to a compact neighborhood of the 
singular orbit. Substituting \(u=h_0(w)\) into \(g\) gives, cf. \eqref{eq:ex-reduced}, 
 \begin{equation}
 w'=v,\quad v'=-cv-G_0(w), \,\,\,  \text{ where } \,\, G_0(w)=w\left(1-\frac{\beta w}{\sqrt{1-w}}\right).
 \label{eq:HT-reduced}
\end{equation}
The corresponding scalar reaction--diffusion equation is $w_t=w_{zz}+G_0(w)$.
The reduced reaction term  has the properties
\begin{equation}
 G_0(0)=G_0(w_*)=0,\,\,\,
 G_0(w)>0\,\,(0<w<w_*),\,\,\,
 G_0'(0)=1,\,\,\,
 G_0'(w_*)=-1-\frac{w_*}{2u_*^2}<0.
 \label{eq:HT-reduced-derivatives}
\end{equation}
%For example,
%\[ G_0'(w) =1-\beta\left( \frac{2w}{\sqrt{1-w}} +\frac{w^2}{2(1-w)^{3/2}}\right).\]
%Writing \(s=\sqrt{1-w}\), a second differentiation yields
%\[ G_0''(w)=-\beta\left(\frac2s+\frac{2w}{s^3}                   +\frac{3w^2}{4s^5}\right)<0\qquad(0\leq w\leq w_*).\]
Thus the reduced equation  \eqref{eq:HT-reduced}
is of Fisher--KPP type.
For \(c>2\sqrt{G_0'(0)}=2\), it has a monotone
heteroclinic  orbit from \(q_-=(w_*,0)\) to \(q_+=(0,0)\).
As in the preceding example, the orbit lies in the
bounded trapping triangle $ \, 0\leq w\leq w_*$, 
$\, -(c/2) w\leq v\leq 0$.
The scalar reduction and its persistence are described
in \cite[Section~6]{CGM}.

We check the existence hypotheses of Section~\ref{sec:ex-existence}.
The reduced connection and its compact closure give (A1). The characteristic polynomial at \(q_\pm\) is $ \mu^2+c\mu+G_0'(w_\pm)$.
By \eqref{eq:HT-reduced-derivatives}, \(q_-\) is a hyperbolic saddle and \(q_+\) is a hyperbolic stable
node. The stable manifold of \(q_+\) is two-dimensional, so the connecting unstable manifold of \(q_-\)
intersects it transversely. This verifies (A3). For (A2), the calculation of \eqref{eq:RM-critical-damping} gives
\begin{equation}
 f_u(u,1-u^2)
 =-\frac{2u^2}{1+u}
 \leq-\frac{2u_*^2}{1+u_*}<0,
 \qquad u_*\leq u\leq1.
 \label{eq:HT-singular-damping}
\end{equation}
The transversal eigenvalue \(-c^{-1}f_u\) is uniformly
positive on the singular front, and the gap persists
on its  sufficiently small compact neighborhood.

The existence
results in Theorems~\ref{thm:ex-zero-diffusion} and \ref{thm:ex-positive-diffusion} for  cases of   $\epsilon=0$ and  $0<\epsilon\ll 1$   
therefore apply: For sufficiently small
\(0<\delta<\delta_0(\beta,c)\) and then
\(0\leq\epsilon<\epsilon_0(\beta,c,\delta)\), there
are fronts of speed \(c\) satisfying
\begin{equation}
 \lim_{x\to-\infty}(u_f(x),w_f(x))=(u_*,w_*),
 \qquad
 \lim_{x\to+\infty}(u_f(x),w_f(x))=(1,0),
 \qquad x=z-ct.
 \label{eq:HT-front-limits}
\end{equation}
For positive diffusion this is the family in
\cite[Theorems~8 and~9]{CGM}. The intermediate
\(\epsilon=0\) fronts are obtained in the same
successive construction.

The singular orbit satisfies $
 u_*\leq u_0(x)\leq1$, $\, 0\leq w_0(x)\leq w_*<1$.
Persistence keeps the  orbits  in the full perturbed system in a fixed
neighborhood of this curve. After decreasing
\(\delta_0\) and \(\epsilon_0(\delta)\), we may
therefore take
\begin{equation}
 m_\beta:=\frac{u_*}{2}\leq u_f(x)\leq2,
 \qquad |w_f(x)|\leq2,\qquad x\in\mathbb R.
 \label{eq:HT-profile-bounds}
\end{equation}
The constants are independent of \(\epsilon,\delta\).
In particular, the reaction functions are smooth on
a neighborhood of the entire front family, despite
the singularity of \(g\) at \(u=0\).

Linearization of \eqref{eq:HT-pde-u}-\eqref{eq:HT-pde-w} about a front gives
\begin{align}
 \lambda U
 &=\epsilon U_{xx}+cU_x+
 \delta^{-1}\left(1-2u_f-\frac{w_f}{(1+u_f)^2}\right)U
 -\delta^{-1}\frac{u_f}{1+u_f}W,
 \label{eq:HT-eigen-u}\\
 \lambda W
 &=W_{xx}+cW_x+
 \frac{\beta w_f^2}{u_f^2}U+
 \left(1-\frac{2\beta w_f}{u_f}\right)W.
 \label{eq:HT-eigen-w}
\end{align}
This is the eigenvalue problem \eqref{eq:U}-\eqref{eq:W}  with  \(c_1=c_2=c\), and
\begin{align}
 a_{\epsilon,\delta}
 &=1-2u_f-\frac{w_f}{(1+u_f)^2},
 &b_{\epsilon,\delta}&=-\frac{u_f}{1+u_f},
 \label{eq:HT-coeff-fast}\\
 p_{\epsilon,\delta}
 &=\frac{\beta w_f^2}{u_f^2},
 &q_{\epsilon,\delta}&=1-\frac{2\beta w_f}{u_f}.
 \label{eq:HT-coeff-slow}
\end{align}
The bounds in \eqref{eq:HT-profile-bounds} give,
pointwise,
\begin{align*}
 &|a_{\epsilon,\delta}(x)|
 \leq |1-2u_f(x)|
       +\frac{|w_f(x)|}{(1+u_f(x))^2}
 \leq3+2=5, 
 &|b_{\epsilon,\delta}(x)|
 =\frac{u_f(x)}{1+u_f(x)}\leq\frac23,\\
 &|p_{\epsilon,\delta}(x)|
 =\frac{\beta |w_f(x)|^2}{u_f(x)^2}
 \leq\frac{4\beta}{m_\beta^2},
 &|q_{\epsilon,\delta}(x)|
 \leq1+\frac{2\beta|w_f(x)|}{u_f(x)}
 \leq 1+\frac{4\beta}{m_\beta}.
\end{align*}
Taking suprema in $x$ verifies Assumption~\ref{a:coefficients},
with $A_\beta=5$,  $B_\beta=2/ 3$, $
 P_\beta=4\beta /(m_\beta^2)$, 
 $Q_\beta=1+(4\beta / m_\beta)$.
These bounds are uniform in \(\epsilon,\delta\)
for fixed \(\beta\).

For the damping condition, set
$
 \nu_\beta=u_*^2 /
 (1+u_*)$. 
By \eqref{eq:HT-singular-damping},
\(f_u\leq-2\nu_\beta\) on the compact singular
front curve. Continuity gives a fixed neighborhood
on which \(f_u\leq-\nu_\beta\).
Choosing the parameter thresholds so that the
perturbed orbits stay in this neighborhood yields
\begin{equation}
 a_{\epsilon,\delta}(x)\leq-\nu_\beta<0,
 \qquad x\in\mathbb R.
 \label{eq:HT-uniform-damping}
\end{equation}
This verifies Assumption~\ref{a:damping} and the
condition of Corollary~\ref{cor:ex-enclosure}.
As in Section~\ref{subsec:RM-application}, the
critical-manifold approximation can also be seen
in the exact identity
\[
 a_{\epsilon,\delta}(x)
 =-\frac{2u_f(x)^2}{1+u_f(x)}
  -\frac{w_f(x)-(1-u_f(x)^2)}{(1+u_f(x))^2}.
\]
At \(\epsilon=0\),  the expression
\(w_f-(1-u_f^2)\) tends to zero uniformly as
\(\delta\to0\). For each fixed \(\delta\), the
subsequent \(\epsilon\)-perturbation keeps this expression
uniformly small.

The slow diagonal block in the linearized operator is
\[
 A_{22}^{\epsilon,\delta}(\lambda)
 =\partial_x^2+c\partial_x+
 1-\frac{2\beta w_f}{u_f}-\lambda.
\]
Since \(\|q_{\epsilon,\delta}\|_\infty\leq Q_\beta\),
Corollary~\ref{a:resolvent} applies.
The Fourier-multiplier estimate for
\(L_0=\partial_x^2+c\partial_x\) and the factorization
\[
 A_{22}^{\epsilon,\delta}(\lambda)
 =\bigl[I+q_{\epsilon,\delta}(L_0-\lambda)^{-1}\bigr]
   (L_0-\lambda)
\]
give
\[
 \|A_{22}^{\epsilon,\delta}(\lambda)^{-1}\|
 \leq 4/ |\lambda|,
 \qquad \operatorname{Re}\lambda\geq0,\quad
 |\lambda|\geq R_{22,\beta}:=\max\{1,2c^2,4Q_\beta\}.
\]
Theorem~\ref{thm:main} therefore gives invertibility
of the full linearized operator whenever
\[
 \operatorname{Re}\lambda\geq0,\qquad
 |\lambda|>R_\beta:=
 \max\{R_{22,\beta},4B_\beta P_\beta/\nu_\beta\}.
\]
The radius $R_\beta$ is independent of \(\epsilon,\delta\)
over the front family, including \(\epsilon=0\).
The parameter restrictions used for existence
are retained.

\section{A mussel--algae model with zero diffusion and different transport terms}
\label{sec:mussel-algae}

The preceding examples have the same transport coefficient in both profile equations. In the mussel--algae model discussed below,
algae are transported by the current without diffusion, whereas mussel dispersal is modeled by diffusion. The
two transport coefficients in the moving frame are therefore different, and the first component has \(\epsilon=0\).

The reduced-loss model discussed in \cite[Section~3(b) and Table~1]{LiuEtAl2012} includes algal
supply and consumption, mussel growth, and a per capita mussel loss rate that decreases with mussel density.
We use the normalized version analyzed in \cite{GhazaryanManukianMussel,GhazaryanManukianSurvey},
with mussel diffusion coefficient equal to one. In the coordinate \(x=z-ct\), the model reads
\begin{align}
 u_t&=(c-\beta)u_x+\rho(1-u-uw),
 \label{eq:MA1}\\
 w_t&=w_{xx}+cw_x+uw-\frac{\gamma w}{1+\alpha w}.
 \label{eq:MA2}
\end{align}
Here \(u\) is the algae concentration, \(w\) is the mussel biomass, and \(\beta>0\) is the advection speed.
We write \(\rho>0\) for the parameter denoted by \(\delta\) in \cite{GhazaryanManukianSurvey}.
It corresponds to \(\delta^{-1}\) in the abstract spectral problem \eqref{eq:U}-\eqref{eq:W} of this paper. The existence construction uses the small ratio
$
 \eta=|c-\beta| / \rho,
$
rather than small \(\rho^{-1}\) by itself.

Assume \(0<\alpha<\gamma<1\). The rest states are
\begin{equation}
 (u_*,w_*)=
 \left(\frac{\gamma-\alpha}{1-\alpha},
       \frac{1-\gamma}{\gamma-\alpha}\right),
 \qquad (1,0).
 \label{eq:MA-rest-states}
\end{equation}
Theorem~4.1 of \cite{GhazaryanManukianSurvey}, with the
diffusion coefficient normalized to one, gives an
\(\eta_0>0\) such that fronts connecting \((u_*,w_*)\)
at \(-\infty\) to \((1,0)\) at \(+\infty\) exist for
\begin{equation}
 \max\{c_*,\beta-\rho\eta_0\}\leq c<\beta+\rho\eta_0,
 \qquad c_*:=2\sqrt{1-\gamma},
 \label{eq:MA-speed-range}
\end{equation}
provided \(c_*<\beta+\rho\eta_0\).
When \(c=\beta\), a front exists if \(\beta\geq c_*\), as stated in Theorem~4.5 of that paper. We keep notation $(u_f,w_f)$ for the front.

For completeness, the reduction underlying this result can be read directly from the profile equations
\begin{equation}
 (c-\beta)u'+\rho(1-u-uw)=0,\qquad
 w''+cw'+uw-\frac{\gamma w}{1+\alpha w}=0.
 \label{eq:MA-profile}
\end{equation}
If \(c\neq\beta\), let
\(\sigma=\operatorname{sgn}(\beta-c)\) and \(v=w'\).
Then
\begin{equation}
 \eta u'=\sigma(1-u-uw),\qquad
 w'=v,\qquad
 v'=-cv-uw+\frac{\gamma w}{1+\alpha w}.
 \label{eq:MA-slow-system}
\end{equation}
The critical branch  of the zeros of the right hand side of the first equation is
\begin{equation}
 u=h_0(w)=1/ (1+w),\qquad 0\leq w\leq w_*.
 \label{eq:MA-critical-branch}
\end{equation}
Its layer eigenvalue is \(-\sigma(1+w)\); hence it is
normally attracting for \(c<\beta\) and normally
repelling for \(c>\beta\).
On this branch the reduced profile equation is
\begin{equation}
 w''+cw'+G(w)=0,\quad \text{ where }\,\,
 G(w)=\frac{(\gamma-\alpha)w(w_*-w)}
              {(1+\alpha w)(1+w)},
 \label{eq:MA-reduced}
\end{equation}
which is a traveling wave equation for the  pde
\begin{equation}
 w_t=w_{zz}+G(w).
 \label{eq:MA-reduced-pde}
\end{equation}
We have
\[
 G(0)=G(w_*)=0,\qquad
 G'(0)=1-\gamma,\qquad
 G'(w_*)=
 -\frac{(\gamma-\alpha)w_*}{(1+\alpha w_*)(1+w_*)}<0.
\]
Also \(G(w)>0\) on \((0,w_*)\) and
\(G(w)\leq(1-\gamma)w\) on \([0,w_*]\).
Thus \eqref{eq:MA-reduced-pde} is of Fisher--KPP type and
has monotone fronts for \(c\geq c_*\).

For $c=\beta$, the first equation in \eqref{eq:MA-profile} is algebraic
and gives $u=1/(1+w)$. Substitution into the second
equation  of  \eqref{eq:MA-profile} reduces the full profile system to \eqref{eq:MA-reduced-pde},
without approximation.
%For \(c=\beta\), the first equation in \eqref{eq:MA-profile} is algebraic, so \eqref{eq:MA-reduced} is exact.
 For small positive
\(\eta= |c-\beta| /\rho\), persistence on the attracting or repelling
slow manifold gives the fronts in
\eqref{eq:MA-speed-range}; see
\cite[Propositions~4.10 and~4.13]{GhazaryanManukianSurvey}.

We next verify the estimates needed for the spectral bound. Fix \(\alpha,\gamma,\beta\) and an admissible
speed \(c\), and consider the nonnegative front family for sufficiently small \(\eta\). The singular front satisfies
$
 0\leq w_0(x)\leq w_*$ and 
$ u_*\leq u_0(x)=1/(1+w_0(x))\leq1$. 

The persistence argument uses a compact portion of the critical manifold containing this orbit and
its rest states. The perturbed orbits remain in a fixed bounded neighborhood. After restricting
\(\eta\) if necessary, we may therefore take
\begin{equation}
 \|u_f\|_\infty\leq M_u:=2,\qquad
 \|w_f\|_\infty\leq M_w:=w_*+1,
 \qquad w_f\geq0.
 \label{eq:MA-uniform-profiles}
\end{equation}
The constants are independent of \(\rho\) within
this family.

Linearization  of  \eqref{eq:MA1}-\eqref{eq:MA2} about \((u_f,w_f)\) gives
\begin{align}
 \lambda U&=(c-\beta)U_x
            -\rho(1+w_f)U-\rho u_fW,
 \label{eq:MA-eig1}\\
 \lambda W&=W_{xx}+cW_x+w_fU+
 \left(u_f-\frac{\gamma}{(1+\alpha w_f)^2}\right)W.
 \label{eq:MA-eig2}
\end{align}
The identification with \eqref{eq:U}--\eqref{eq:W} is
\begin{equation}
 \epsilon=0,\qquad c_1=c-\beta,\qquad c_2=c,
 \qquad \delta^{-1}=\rho,
 \label{eq:MA-identification}
\end{equation}
with
\begin{equation}
 a=-(1+w_f),\quad  b=-u_f,\quad 
 p=w_f,\quad
 q=u_f-\frac{\gamma}{(1+\alpha w_f)^2}.
 \label{eq:MA-coefficients}
\end{equation}
In particular,
\begin{equation*}
 \|a\|_\infty\leq1+M_w,  \quad a(x)\leq-1,\quad 
 \|b\|_\infty\leq M_u,\quad
 \|p\|_\infty\leq M_w, \quad
 \|q\|_\infty
 \leq M_u+\gamma=:Q_{\rm MA},
\end{equation*}
where the last bound uses \(1+\alpha w_f\geq1\).

The fast diagonal block in the linearized operator is
\begin{equation}
 A_{11}(\lambda)
 =(c-\beta)\partial_x-\rho(1+w_f)-\lambda.
 \label{eq:MA-A11}
\end{equation}
Its domain is \(H^1(\mathbb R)\) for \(c\neq\beta\)
and \(L^2(\mathbb R)\) for \(c=\beta\).
For \(\operatorname{Re}\lambda\geq0\),
\[
 -\operatorname{Re}\langle A_{11}(\lambda)U,U\rangle
 \geq(\rho+\operatorname{Re}\lambda)\|U\|_2^2.
\]
The same inequality holds for the adjoint operator, so the
closed-range argument of Lemma~\ref{lem:A11} gives
$
 \|A_{11}(\lambda)^{-1}\|
 \leq 1/ (\rho+\operatorname{Re}\lambda)
 \leq1/\rho$.
This argument holds for every \(\rho>0\); it does not require the small-\(\delta\) range in the earlier parametrization.

For the slow  diagonal block of the linearized operator
$
 A_{22}(\lambda)
 =\partial_x^2+c\partial_x+q(x)-\lambda$,
Corollary~\ref{a:resolvent} and
\(\|q\|_\infty\leq Q_{\rm MA}\)  imply
\[
 \|A_{22}(\lambda)^{-1}\|\leq 4/|\lambda|,
 \qquad
 \operatorname{Re}\lambda\geq0,\quad
 |\lambda|\geq R_{22,{\rm MA}}
 :=\max\{1,2c^2,4Q_{\rm MA}\}.
\]
Since \(A_{12}=-\rho u_f\) and \(A_{21}=w_f\),
\[
 \|A_{11}^{-1}A_{12}A_{22}^{-1}A_{21}\|
 \leq\frac1\rho\,\rho M_u
       \frac4{|\lambda|}M_w
 =\frac{4M_uM_w}{|\lambda|}.
\]
The Schur complement is therefore invertible whenever
\[
 \operatorname{Re}\lambda\geq0,\qquad
 |\lambda|>R_{\rm MA}:=
 \max\{R_{22,{\rm MA}},4M_uM_w\}.
\]
The resulting spectral  exclusion holds for the full spectrum, uniformly in \(\rho\) over the front family just
specified. The radius may depend on the fixed speed \(c\). Uniformity over an expanding interval of speeds is not asserted.

For \(c=\beta\), \eqref{eq:MA-A11} reduces to the multiplication operator
$
 A_{11}(\lambda)=-\rho(1+w_f)-\lambda,
% \label{eq:MA-A11-algebraic}
$
whose inverse is multiplication by $ -1/ (\rho(1+w_f(x))+\lambda)$.  Its norm has the same bound \(\rho^{-1}\).
Thus the first-order case \(c\neq\beta\) and the multiplication case \(c=\beta\) satisfy the same spectral estimate.

\section{A reaction-scale formulation and  FitzHugh--Nagumo system}
\label{sec:rho-formulation}

\subsection{Removing the  smallness assumption on $\delta$}
The smallness assumption on the parameter denoted by $\delta$ in Sections \ref{S:scalar}-\ref{S:BioMod}
 is not needed for the high-frequency estimate.  Indeed, it is more
natural to write the coefficient of the strongly damped reaction term as an
independent parameter $\rho>0$.  The inverse of the corresponding diagonal
block is of order $\rho^{-1}$, while the coupling from the regular component
into that equation is of order $\rho$.  These two factors cancel in the Schur
complement.  This observation gives the following parameter-uniform statement.

\begin{proposition}[Uniform bound for an arbitrary reaction scale]
\label{prop:rho-uniform-bound}
Let $\epsilon\geq 0$ and $\rho>0$, and consider the eigenvalue problem on
$L^2(\mathbb R)\times L^2(\mathbb R)$
\begin{eqnarray}
\label{eq:rho-eigenvalue-problem1}
 \lambda u
 &=&\epsilon u_{xx}+c_1u_x+\rho a(x)u+\rho b(x)v,\\
 \label{eq:rho-eigenvalue-problem2}
\lambda v
 &=&d v_{xx}+c_2v_x+p(x)u+q(x)v .
\end{eqnarray}
Assume that $c_1,c_2\in\mathbb R$, $d\geq d_*>0$, and that
\[
 a(x)\leq-\nu<0
 \qquad\text{for  }x\in\mathbb R,
\]
where $\nu$ is independent of $\epsilon$ and $\rho$.  Assume also that
$a$, $b$, $p$, $q\in L^\infty(\mathbb R)$, with bounds independent of the parameters and
of the wave under consideration.  Finally, let  
$C_2$, $R_2>0$ be the constants independent of $\epsilon$ and $\rho$, such that
\begin{equation}
\label{eq:regular-block-resolvent}
 \left\|
 \big(d\partial_x^2+c_2\partial_x+q-\lambda\big)^{-1}
 \right\|_{L^2\to L^2}
 \leq C_2/ |\lambda|
\end{equation}
whenever $\operatorname{Re}\lambda\geq0$ and $|\lambda|\geq R_2$.

Then there is an $R>0$, independent of both $\epsilon\geq0$ and
$\rho>0$, such that \eqref{eq:rho-eigenvalue-problem1}-\eqref{eq:rho-eigenvalue-problem2}  has no nonzero
$L^2$ solution when
\[
 \operatorname{Re}\lambda\geq0,
 \qquad |\lambda|>R.
\]
For example, one may take any
\[
 R>\max\left\{R_2,
 C_2\|b\|_\infty\|p\|_\infty/ \nu \right\}.
\]
Consequently, all point spectrum of \eqref{eq:rho-eigenvalue-problem1}-\eqref{eq:rho-eigenvalue-problem2} in the
closed right half-plane is contained in a closed half-disk whose radius is independent of
$\epsilon\geq0$ and for all $\rho>0$.
\end{proposition}

\begin{proof}
The fast diagonal block of the  linearized  operator
$
A_{11}(\lambda)=\epsilon\partial_x^2+c_1\partial_x+\rho a-\lambda
$
is sectorial and 
\[
\|A_{11}(\lambda)^{-1}\|
\leq\frac1{\rho\nu+\operatorname{Re}\lambda}
\leq\frac1{\rho\nu},\qquad \operatorname{Re}\lambda\geq0.
\]
The argument is the same as in Lemma~\ref{lem:A11}, on the respective
second-order, first-order, or multiplication-operator domains.
Let $A_{22}(\lambda)=d\partial_x^2+c_2\partial_x+q-\lambda$.
By \eqref{eq:regular-block-resolvent},
\[
\|A_{11}(\lambda)^{-1}\rho bA_{22}(\lambda)^{-1}p\|
\leq C_2\|b\|_\infty\|p\|_\infty /(\nu|\lambda|)<1
\]
for $|\lambda|>R$ in the closed right half-plane.
The Schur-complement argument of Theorem~\ref{thm:main} then
excludes nonzero solutions. The bound is independent of
$\epsilon\geq0$ and $\rho>0$.
\end{proof}

Setting $\rho=1/\delta$ recovers the earlier notation.  The proposition shows, however, that the restriction
that $\delta$ be small was an artifact of that parametrization: the argument is
uniform for every $\rho>0$, equivalently for every finite $\delta>0$.  The
estimate is not asserted at $\rho=0$, where the damping and the corresponding
coupling disappear simultaneously and $A_{11}$ need not be invertible on the
imaginary axis.

\subsection{The diffusive FitzHugh--Nagumo system }
\label{subsec:agj-example}

As an example, consider system (7.2) of
Alexander, Gardner, and Jones~\cite{AGJ}.  They consider
\begin{eqnarray}
\label{eq:agj-original1}
 r_t&=&r_{xx}+f(r)-s,\\
 s_t&=&\delta_{\rm AGJ}s_{xx}
       +\varepsilon_{\rm AGJ}(r-\gamma s),\label{eq:agj-original2}
\end{eqnarray}
where $f$ is the FitzHugh--Nagumo cubic term, $\varepsilon_{\rm AGJ}>0$, $0<\gamma<1$, and $\delta_{\rm AGJ}=O(\varepsilon_{\rm AGJ})$.  We reverse the order of the components and set
$
 \epsilon=\delta_{\rm AGJ}$,
$
 \rho=\varepsilon_{\rm AGJ}$,
and set $u=s$, $w=r$. Then \eqref{eq:agj-original1}-\eqref{eq:agj-original2} becomes
\begin{eqnarray}
\label{eq:agh-rho-form1}
 u_t&=&\epsilon u_{xx}+\rho(w-\gamma u),\\
 w_t&=&w_{xx}+f(w)-u. \label{eq:agh-rho-form2}
\end{eqnarray}
The assumption $\delta_{\rm AGJ}=O(\varepsilon_{\rm AGJ})$ in \cite{AGJ} reads $\epsilon=O(\rho)$.  This relation is used in their singular-perturbation construction, but it is not required for the uniform high-frequency bound below. The parameter $\gamma$ is assumed to be fixed. 

Let $(\bar u,\bar w)$ be a traveling pulse. In the moving coordinate, the linearized eigenvalue problem is  
\begin{eqnarray}
\label{eq:agj-linearized-rho1}
 \lambda U
 &=&\epsilon U_{xx}+cU_x-\rho\gamma U+\rho W,\\
\label{eq:agj-linearized-rho2}
 \lambda W
 &=&W_{xx}+cW_x+f'(\bar w)W-U.
\end{eqnarray}
This is \eqref{eq:rho-eigenvalue-problem1}-\eqref{eq:rho-eigenvalue-problem2} with
$
 a=-\gamma$,
$ b=1$,
$p=-1$,
 $q=f'(\bar w)$,
 $c_1=c_2=c$.
The damping condition holds with $\nu=\gamma$.  For the pulse family under consideration, assume the profiles and speeds are uniformly bounded: $\|\bar w\|_\infty\leq M$ and $|c|\leq C$. Since $f$ is cubic, $Q_*:=\max_{|y|\leq M}|f'(y)|$ bounds $\|f'(\bar w)\|_\infty$ uniformly.  The operator  $ \partial_x^2+c\partial_x+f'(\bar w)-\lambda$
has the standard    resolvent estimate \eqref{eq:regular-block-resolvent}.  Proposition~\ref{prop:rho-uniform-bound} therefore yields a radius $R$ independent of both small parameters such that
\eqref{eq:agj-linearized-rho1}-\eqref{eq:agj-linearized-rho2} has no eigenvalues with $\operatorname{Re}\lambda\geq0$ and $|\lambda|>R$.  In particular, the conclusion does not require either $\rho$ to be bounded away from zero or the
relation $\epsilon=O(\rho)$.

%\subsection{Effect on the argument of \cite{AGJ}} \label{subsec:effect-on-agj}

Proposition~\ref{prop:rho-uniform-bound} gives an alternative to the exclusion of   eigenvalues $\lambda$  with large  modulus in \cite[Section~7.B]{AGJ} for the closed right half-plane.  After their usual $|\lambda|^{1/2}$ scaling, formula  (7.12) in \cite{AGJ} is obtained.  As $\delta_{\rm AGJ}\to0$, some spatial eigenvalues of that system are $O(\delta_{\rm AGJ})$ and hence are not uniformly separated from the imaginary axis.  The attracting property in the Grassmannian used in their general argument is consequently too weak to dominate the $|\lambda|^{-1}$ terms.  Applied directly, that argument would force the radius of $K$ to increase as $\delta_{\rm AGJ}\to0$.
In \cite{AGJ}, the authors  overcome this loss of uniform separation by exploiting the fact that the nonautonomous coefficient occurs only in the fast variables.  They introduce a mixed slow-variable rescaling in (7.13), pass to the limiting system (7.14), and verify a uniform splitting for that rescaled spatial system.  This proves that a parameter-independent outer circle can nevertheless be chosen.

For $\operatorname{Re}\lambda\geq0$, Proposition~\ref{prop:rho-uniform-bound} gives the exclusion of  unstable of  eigenvalues $\lambda$  with large  modulus   directly. The inverse of the $U$-block contributes $(\rho\gamma)^{-1}$, the coupling
contributes $\rho$, and the resolvent of $W$-block  contributes $O(|\lambda|^{-1})$. The resulting bound is independent of both small parameters.

This argument  provides an alternative  to the proof of the  exclusion  of  the  eigenvalues $\lambda$  with large  modulus in the closed right half-plane in \cite{AGJ}, and at the same time causes no change  for the remaining bundle construction and eigenvalue count of \cite{AGJ}.

\section*{Acknowledgements}

A.G.  was in part supported by the American Mathematical Society (AMS) and the Simons Foundation through the AMS-Simons Research Enhancement Grant for PUI Faculty. 

Y.L. was supported by the NSF grant  DMS-2106157, and would like to thank the Courant Institute of Mathematical Sciences and especially Prof.\ Lai-Sang Young for the opportunity to visit CIMS.

\section*{Data Availability} 
No datasets were generated or analyzed in this paper.
\section*{Conflict of Interests}
The authors report no conflict of interests.

\section*{Declaration of AI use}
The authors used ChatGPT (OpenAI, GPT‑6) to assist with  LaTeX typesetting of the handwritten notes, improving clarity of the exposition, and proofreading. 
The initial idea, all mathematical proofs and calculations have been produced  by the authors and stemmed from  their earlier works. 
The authors  take full responsibility for the manuscript.


\begin{thebibliography}{99}

\bibitem{AGJ}
Alexander, J.~C., Gardner, R.~A., Jones, C.~K.~R.~T.:
A topological invariant arising in the stability analysis of
travelling waves.
J. Reine Angew. Math. \textbf{410}, 167--212 (1990).  \url{ http://eudml.org/doc/153264}

\bibitem{CGM}
Cai, H., Ghazaryan, A., Manukian, V.:
Fisher--KPP dynamics in diffusive Rosenzweig--MacArthur and
Holling--Tanner models.
Math. Model. Nat. Phenom. \textbf{14},
Article 404 (2019). \url{https://doi.org/10.1051/mmnp/2019017}

\bibitem{Fenichel1979}
Fenichel, N.:
Geometric singular perturbation theory for ordinary
differential equations.
J. Differential Equations \textbf{31}, 53--98 (1979).
\url{https://doi.org/10.1016/0022-0396(79)90152-9}

\bibitem{Ger}
Gerhat, B.:
Schur complement dominant operator matrices.
J. Funct. Anal. \textbf{286}(2), 110--195 (2024).
\url{https://doi.org/10.1016/j.jfa.2023.110195}

\bibitem{GLLM}
Ghazaryan, A., Lafortune, S., Latushkin, Y., Manukian, V.:
Stability of fronts in the diffusive Rosenzweig--MacArthur model.
Stud. Appl. Math. \textbf{153}, e12755 (2024).
\url{https://doi.org/10.1111/sapm.12755}


\bibitem{GhazaryanManukianSurvey}
Ghazaryan, A., Manukian, V.:
KPP dynamics in predator--prey models: A survey and a
mussel--algae case study.
Stud. Appl. Math. \textbf{157}, e70293 (2026).
\url{https://doi.org/10.1111/SAPM.70293}

\bibitem{GhazaryanManukianMussel}
Ghazaryan, A., Manukian, V.:
Coherent structures in a model for mussel--algae interaction.
SIAM J. Appl. Dyn. Syst. \textbf{14}(2),
893--913 (2015). \url{   https://doi.org/10.1137/130949944}

\bibitem{Jones1995}
Jones, C.~K.~R.~T.:
Geometric singular perturbation theory.
In: Dynamical Systems (Montecatini Terme, 1994).
Lecture Notes in Mathematics, vol.~1609, pp.~44--118.
Springer, Berlin (1995).
\url{https://doi.org/10.1007/BFb0095239}

\bibitem{Kuehn}
Kuehn, C.:
Multiple Time Scale Dynamics.
Applied Mathematical Sciences, vol.~191.
Springer (2015).
\url{https://doi.org/10.1007/978-3-319-12316-5}

\bibitem{LiuEtAl2012}
Liu, Q.-X., Weerman, E.~J., Herman, P.~M.~J., Olff, H.,
van~de~Koppel, J.:
Alternative mechanisms alter the emergent properties of
self-organization in mussel beds.
Proc. R. Soc. B  \textbf{279},
2744--2753 (2012).
\url{https://doi.org/10.1098/rspb.2012.0157}

\bibitem{Pazy}
Pazy, A.:
Semigroups of Linear Operators and Applications to
Partial Differential Equations.
Applied Mathematical Sciences, vol.~44.
Springer (1983).
\url{https://doi.org/10.1007/978-1-4612-5561-1}

\bibitem{Szmolyan1991}
Szmolyan, P.:
Transversal heteroclinic and homoclinic orbits in singular
perturbation problems.
J. Differential Equations \textbf{92}, 252--281 (1991).
\url{https://doi.org/10.1016/0022-0396(91)90049-F}

\bibitem{Tre}
Tretter, C.:
Spectral Theory of Block Operator Matrices and Applications.
Imperial College Press, 296~pp. (2008).
\url{https://doi.org/10.1142/p493}

\bibitem{Zhang}
Zhang, F.:
The Schur Complement and Its Applications.
Springer, 300~pp. (2005). \url{https://doi.org/10.1007/b105056}

\end{thebibliography}
\end{document}